\documentclass[reqno,11pt,a4paper]{amsart}
\usepackage[a4paper,left=30mm,right=30mm,top=30mm,bottom=30mm,marginpar=20mm]{geometry}
\usepackage{amsmath}
\usepackage{amssymb}
\usepackage{amsthm}
\usepackage{mathrsfs}
\usepackage{setspace}
\usepackage{xcolor}
\usepackage{pict2e}
\usepackage{graphicx}
\usepackage{enumitem}

\usepackage{tikz}

\setlist[enumerate]{font=\normalfont}

\usepackage[colorlinks=true, linkcolor=blue, urlcolor=blue, citecolor=green]{hyperref}

\newcommand{\mvert}{\mathrel{
		\begingroup
		\begin{picture}(7,7)
			\roundcap\roundjoin
			\linethickness{0.6pt}
			\polyline(0,7)(0,0)(7,0)
		\end{picture}
		\endgroup
}}

\newcommand{\hint}{%
  \mathopen{\kern0.25em\rule[0.55ex]{0.50em}{0.35pt}\kern-0.75em}%
  \int\nolimits
}

\newcommand{\Frm}{\mathrm{F}}

\newcommand{\Irm}{\mathrm{I}}

\newcommand{\Nrm}{\mathrm{N}}

\newcommand{\Prm}{\mathrm{P}}

\newcommand{\Srm}{\mathrm{S}}

\newcommand{\ISrm}{\mathrm{IS}}
\newcommand{\IBrm}{\mathrm{IB}}
\newcommand{\IFrm}{\mathrm{IF}}
\newcommand{\IPrm}{\mathrm{IP}}

\newcommand{\Lcal}{\mathcal{L}}

\newcommand{\Bbf}{\mathbf{B}}

\newcommand{\Mbf}{\mathbf{M}}

\newcommand{\dd}{\;\mathrm{d}}

\newcommand{\N}{\mathbb{N}}
\newcommand{\R}{\mathbb{R}}

\newcommand{\Z}{\mathbb{Z}}

\newcommand{\FI}{\mathbf{F}_{\Irm}}
\newcommand{\FN}{\mathbf{F}_{\Nrm}}

\newcommand{\pbf}{\mathbf{p}}
\newcommand{\tbf}{\mathbf{t}}

\newcommand{\Lip}{\mathrm{Lip}}

\newcommand{\supp}{\mathrm{supp}\hspace{0.2em}}

\newenvironment{subproof}[1][]
  {\par\vspace{0.5\baselineskip}
   \noindent{#1.}}
  {\par}

\newtheorem{definition}{Definition}[section]
\newtheorem{proposition}[definition]{Proposition}
\newtheorem{lemma}[definition]{Lemma}
\newtheorem{theorem}[definition]{Theorem}
\newtheorem{corollary}[definition]{Corollary}
\newtheorem*{claim}{Claim}
\newtheorem*{theorem*}{Theorem}

{\theoremstyle{remark}}

\numberwithin{equation}{section}

\begin{document}

\title[Normal and Integral Filling Norms]{Normal and Integral Filling Norms}
	
\begin{abstract} We establish that the normal and integral filling norms are bi-Lipschitz equivalent on integral boundaries in Euclidean space. As a consequence, we answer questions of H.~Federer, B.~White, and R.~Young concerning filling volumes, flat norms, and the closure of integral flat chains, as well as a question of G.~Alberti and A.~Marchese on lifting circle-valued flat chains of finite mass.
    	
\vspace{.5em}
\noindent\textsc{Date:} \today{}
\end{abstract}

\author{Luca Gennaioli}
\address{Centro Ennio De Giorgi, Scuola Normale Superiore, Piazza dei Cavalieri 3, 56126 Pisa, Italy}
\email{luca.gennaioli@sns.it}

\author{Luca Marinucci}
\address{Gran Sasso Science Institute, Viale F. Crispi 7, 67100 L'Aquila, Italy}
\email{luca.marinucci@gssi.it}
	
\author{Filip Rindler}
\address{Mathematics Institute, University of Warwick, Coventry, CV4 7AL, United Kingdom}
\email{F.Rindler@warwick.ac.uk}
	
\author{Harry Turnbull}
\address{Mathematics Institute, University of Warwick, Coventry, CV4 7AL, United Kingdom}
\email{harry.turnbull@warwick.ac.uk}

\maketitle

\section{Introduction}

Fix $d \in \N$ and take $k \in \N_{0}$ with $k \leq d$. In their seminal paper~\cite{FedererFleming60}, H.~Federer and W.~Fleming introduced the chain complex $\Irm_{\bullet}(\R^{d})$ of integral currents on $\R^{d}$ as a framework suitable for the study of geometric variational problems, and they demonstrated the efficacy of this framework by formulating and resolving a version of the Plateau problem. In particular, they demonstrated that, for
\begin{align*}
    T \in \IBrm_{k}(\R^{d}) := \{\partial R: R \in \Irm_{k+1}(\R^{d})\},
\end{align*}
the space of \textbf{integral $k$-boundaries}, the infimum in the following \textbf{integral filling norm} (which is sometimes also called the \emph{homogeneous flat norm}) of $T$ is attained:
\begin{align}\label{IntFillingNorm}
    \FI^{\circ}(T) := \inf\{\Mbf(R): R \in \Irm_{k+1}(\R^{d}), \hspace{0.2em} \partial R = T\}.
\end{align}
In other words, there is a \emph{mass-minimising} integral $(k+1)$-current spanning the boundary $T$. In particular, one can take $T$ to be the boundary of an oriented $(k+1)$-submanifold of $\R^{d}$ as in more classical formulations of the Plateau problem. On the other hand, since the integral currents in $\R^{d}$ form a chain complex of abelian groups, one may also consider the Plateau problem with boundary $nT$ for $n \in \N$. In this case, one would expect that
\begin{align}\label{IntFillingHom}
    \FI^{\circ}(n T) = n \cdot \FI^{\circ}(T) \hspace{1em} \text{for $T \in \IBrm_{k}(\R^{d})$ and $n \in \N$.}
\end{align}
Since $\Irm_{d+1}(\R^{d}) = \{0\}$, one can immediately deduce \eqref{IntFillingHom} in the case $k=d$; in the case $k=d-1$, one can use the constancy theorem (see~\cite[4.1.7]{Federer69book}) to again deduce \eqref{IntFillingHom}. Furthermore, H.~Federer established \eqref{IntFillingHom} affirmatively in the cases $k=d-2$ and $k=0$ (see~\cite[5.10, 5.12]{Federer74}); more recently, H.~Brezis and P.~Mironescu demonstrated that \eqref{IntFillingHom} is true in these cases using techniques from optimal transport~\cite[Theorem 4, Remark 5(1)]{BrezisMironescu19}. On the other hand, in~\cite{Young63}, L.~C.~Young gave an example of a 
$T \in \IBrm_{1}(\R^{4})$ with 
\begin{align*}
    \FI^{\circ}(2T) < 2 \cdot \FI^{\circ}(T),
\end{align*}
establishing the surprising fact that \eqref{IntFillingHom} is false in the case $(k,d)=(1,4)$. More general examples were subsequently developed in~\cite{Morgan84,White84} by F.~Morgan and B.~White. 

The failure of \eqref{IntFillingHom} demonstrates that the integral filling norm is not positively $1$-homogeneous in general. In contrast, the \textbf{normal filling norm}
\begin{align*}
    \FN^{\circ}(T) := \inf\{\Mbf(R): R \in \Nrm_{k+1}(\R^{d}), \hspace{0.2em} \partial R = T\}, \hspace{1em} T \in \IBrm_{k}(\R^{d}),
\end{align*}
is positively $1$-homogeneous. Here, $(\Nrm_{\bullet}(\R^{d}),\partial)$ is the chain complex of normal currents, also introduced by H.~Federer and W.~Fleming in~\cite{FedererFleming60}; the positive $1$-homogeneity of $\FN^{\circ}$ follows from the fact that $\Nrm_{k+1}(\R^{d})$ is a vector space (as opposed to $\Irm_{k+1}(\R^{d})$, which is merely an abelian group). In fact, in~\cite[5.8]{Federer74}, H.~Federer demonstrated that 
\begin{align}\label{NormalFillingStable}
    \FN^{\circ}(T) = \lim_{n \to \infty} \frac{\FI^{\circ}(n \cdot T)}{n} \hspace{1em} \text{for $T \in \IBrm_{k}(\R^{d})$}.
\end{align}
The aforementioned examples of F.~Morgan, B.~White, and L.~C.~Young therefore demonstrate that the integral and normal filling norms do not coincide in general. Nevertheless, one can still ask whether the pathological behaviour exhibited by these examples can be controlled in the following sense: Is there a constant $C > 0$ (depending only on $k$ and $d$) such that 
\begin{align}\label{FIFN?}
    \FI^{\circ}(T) \leq C \cdot \FN^{\circ}(T) \hspace{1em} \text{for $T \in \IBrm_{k}(\R^{d})$}?
\end{align}
This question was posed for oriented curves by B. White as \cite[Problem 1.13 (c)]{Brothers1986OpenProblems} (see also \cite{White84}). The inequality \eqref{FIFN?} was also investigated by F.~J.~Almgren: As B.~White reports in \cite[p.696-697]{White98}, Almgren claimed to have an (unpublished) proof of \eqref{FIFN?} which exploited his celebrated regularity theory. 

It follows from \eqref{NormalFillingStable} that \eqref{FIFN?} is equivalent to the existence of $C > 0$ (depending only on $k$ and $d$) such that
\begin{align}\label{FIFNEquiv}
    n\cdot\FI^{\circ}(T) \leq C \cdot \FI^{\circ}(nT) \hspace{1em} \text{for $T \in \IBrm_{k}(\R^{d})$ and $n \in \N$}.
\end{align}
In \cite{Young18}, R. Young made significant progress towards establishing \eqref{FIFNEquiv} by demonstrating that there is a constant $C_{n} > 0$ (depending only on $n$, $k$, and $d$) such that
\begin{align*}
    n\cdot\FI^{\circ}(T) \leq C_{n} \cdot \FI^{\circ}(nT) \hspace{1em} \text{for $T \in \IBrm_{k}(\R^{d})$}.
\end{align*}
We also remark that P.~Bonicatto, G.~Del Nin, and F.~Rindler established another equivalent formulation of \eqref{FIFN?} in \cite[Lemma 5.8]{BonicattoDelNinRindler25} using the theory of \emph{space-time currents}.

In this paper, we fully resolve the question above in the affirmative: 

\begin{theorem}\label{tm:FIFN} There is $C > 0$ (depending only on $k$ and $d$) such that
\begin{align*}
    \FI^{\circ}(T) \leq C \cdot \FN^{\circ}(T) \hspace{1em} \text{for $T \in \IBrm_{k}(\R^{d})$}.
\end{align*}
\end{theorem}

Two fundamental quantities associated to normal and integral currents are the \textbf{normal} and \textbf{integral flat norms}:
\begin{align*}
    \FN(T) &:= \inf\{\Mbf(T-\partial R)+\Mbf(R): R \in \Nrm_{k+1}(\R^{d})\}, \hspace{1em} T \in \Nrm_{k}(\R^{d}), \\
    \FI(T) &:= \inf\{\Mbf(T-\partial R)+\Mbf(R): R \in \Irm_{k+1}(\R^{d})\}, \hspace{1em} T \in \Irm_{k}(\R^{d}).
\end{align*}
In Section \ref{s:Flat}, we use the Federer--Fleming theory of slicing (see \cite[Section 4.3]{Federer69book}) to obtain the following result as a consequence of Theorem \ref{tm:FIFN}:

\begin{corollary}\label{cr:Flat} There is $C > 0$ (depending only on $k$ and $d$) such that
\begin{align*}
    \FI(T) \leq C \cdot \FN(T) \hspace{1em} \text{for $T \in \Irm_{k}(\R^{d})$}.
\end{align*}
\end{corollary}

By completing $\Nrm_{\bullet}(\R^{d})$ and $\Irm_{\bullet}(\R^{d})$ with respect to $\FN$ and $\FI$, we obtain the complexes $\Frm_{\bullet}(\R^{d})$ and $\IFrm_{\bullet}(\R^{d})$ of \textbf{flat} and \textbf{integral flat chains} respectively. As an immediate consequence of Corollary \ref{cr:Flat}, we obtain

\begin{corollary}\label{cr:FlatvsIntegralFlat} $\IFrm_{k}(\R^{d})$ is $\FN$-closed in $\Frm_{k}(\R^{d})$.
\end{corollary}

This resolves the global version of a question of H.~Federer (see \cite{Federer78}); the local version, for a compact Lipschitz neighbourhood retract $K \subset \R^{d}$, stated in \cite[p.~317]{Federer78} proceeds from the global version via the characterisation of $\{T \in \IFrm_{k}(\R^{d}): \supp T \subset K\}$ given in \cite[4.4.1]{Federer69book}. 

\subsection*{Proof Strategy} We shall now describe the strategy of the proof of Theorem \ref{tm:FIFN}; in what follows, we defer the reader to Section \ref{s:Defns} for the relevant notation. By following the argument of the proof of~\cite[Corollary 1.3]{Young18}, we first reduce Theorem \ref{tm:FIFN} to the analogous problem for currents which are supported in the cubical complex $\ISrm_{\bullet}(\R^{d})$:

\begin{theorem}\label{tm:SkeletalFIFN} Take $T \in \ISrm_{k}(\R^{d})$ and suppose that $T = \partial R$ for some $R \in \Srm_{k+1}(\R^{d})$. Then there is $S \in \ISrm_{k+1}(\R^{d})$ with
\begin{align*}
    \partial S &= T, & \Mbf(S) \leq C \cdot \Mbf(R)
\end{align*}
where $C > 0$ depends only on $k$ and $d$.
\end{theorem}

Take $T \in \ISrm_{k}(\R^{d})$ with $T=\partial R$ for some $R \in \Srm_{k+1}(\R^{d})$. To construct an integral filling of $T$ with mass comparable to the mass of $R$, one can first try to \emph{round} the coefficients of $R$; for this purpose, we introduce the quotient map $[\cdot]: \R \to \R/\Z$ and equip $\R/\Z$ with the unique norm $\vert \cdot \vert$ satisfying $\vert [t]\vert = \vert t \vert$ for $t \in [-1/2,1/2]$. 

If, for $Q \in \Delta_{k+1}$, we lift each $[R_{Q}] \in \R/\Z$ to some $\tilde{R}_{Q} \in [-1/2,1/2]$ with $R_{Q}-\tilde{R}_{Q} \in \Z$, then we can set
\begin{align}\label{NaiveLift}
    \tilde{R} = \sum_{Q \in \Delta_{k+1}} \tilde{R}_{Q} \cdot [\![Q]\!] \in \Srm_{k+1}(\R^{d}).
\end{align}
Notice that $[\tilde{R}]=[R]$ and $\Mbf(\tilde{R})\leq\Mbf(R)$; we therefore have
\begin{align*}
    R - \tilde{R} &\in \ISrm_{k+1}(\R^{d}), & \Mbf(R- \tilde{R}) \leq 2 \cdot \Mbf(R).
\end{align*}
However, $R - \tilde{R}$ need not be a filling of $T$ since we may have $\partial \tilde{R} \neq 0$. In particular, to prove Theorem \ref{tm:SkeletalFIFN}, we need to find a better lifting $\tilde{R}$ of $[R]$:

\begin{theorem}\label{tm:CircleLifting} Take $R \in \Srm_{k+1}(\R^{d};\R/\Z)$ with $\partial R = 0$. Then there is $\tilde{R} \in \Srm_{k+1}(\R^{d})$ with
\begin{align}\label{cc:CircleLifting}
    [\tilde{R}] &= R, & \partial \tilde{R} &= 0, & \Mbf(\tilde{R}) \leq C \cdot \Mbf(R),
\end{align}
where $C > 0$ depends only on $k$ and $d$.
\end{theorem}

Indeed, given Theorem \ref{tm:CircleLifting}, the proof of Theorem \ref{tm:SkeletalFIFN} proceeds as follows:

\begin{proof}[Proof of Theorem \ref{tm:SkeletalFIFN}] Since $\partial [R] = 0$, we can appeal to Theorem \ref{tm:CircleLifting} to obtain $\tilde{R} \in \Srm_{k+1}(\R^{d})$ satisfying \eqref{cc:CircleLifting}. Set $S = R-\tilde{R}$, so that
\begin{align*}
    [S] &= 0, & \partial S &= \partial(R-\tilde{R}) = T, & \Mbf(S) &\leq (1+C) \cdot \Mbf(R).
\end{align*}
In particular, $S \in \ISrm_{k+1}(\R^{d})$ and the result follows.
\end{proof}

It turns out that the main obstruction to constructing a lift in the sense of Theorem \ref{tm:CircleLifting} is \emph{branching}: In Section \ref{s:NonBranching}, we introduce a \emph{non-branching} condition for $\R/\Z$-valued skeletal cycles and show that, in this case, Theorem \ref{tm:CircleLifting} reduces to the $\nu=2$ case of the deep result \cite[Theorem 1.2]{Young18} of R.~Young. We then quantify the \emph{total branching} of a general $\R/\Z$-valued skeletal cycle in Section \ref{s:Branching}.  

In Section \ref{s:CircleLifting}, we prove Theorem \ref{tm:CircleLifting} in two stages: We first round the $\R/\Z$-valued skeletal cycle to a skeletal current with coefficients in $\{0,[1/2]\}$ and show that the boundary defect produced by this rounding procedure can be controlled via the branching introduced in Section \ref{s:Branching}. We then fill this boundary defect using a multiscale argument in the spirit of \cite[Section 4]{Young18}. 

\subsection*{Applications} We now discuss several applications of Theorems \ref{tm:FIFN} and \ref{tm:SkeletalFIFN}.

In \cite{AlbertiMarchese23?}, A.~Marchese and G.~Alberti asked if every $\R/\Z$-valued flat $k$-chain of finite mass arises as the quotient of an $\R$-valued flat $k$-chain of finite mass (see \cite[Section 2]{AlbertiMarchese23?} for the relevant definitions). They established this in the cases $k \in \{0,1,d-1,d\}$ and they demonstrated that, in general, it suffices to prove a lifting result for polyhedral chains which we can now establish:

\begin{corollary}\label{cr:BRP} Take $P \in \Prm_{k+1}(\R^{d})$ and suppose that $\partial P \in \IPrm_{k}(\R^{d})$. Then there is $Q \in \IPrm_{k+1}(\R^{d})$ with 
\begin{align*}
    \partial Q &= \partial P, & \Mbf(Q) &\leq C \cdot \Mbf(P)
\end{align*}
where $C > 0$ depends only on $k$ and $d$. In particular, the quotient map $[\cdot]: \R \to \R/\Z$ satisfies the \emph{bounded ratio property} $BR(k+1,C)$ of \cite[Definition 5.3]{AlbertiMarchese23?}. 
\end{corollary}

\begin{proof} We apply Theorem \ref{tm:FIFN} to $\partial P$ to obtain $S \in \Irm_{k+1}(\R^{d})$ with
\begin{align*}
    \partial S &= \partial P, & \Mbf(S) &\leq C \cdot \Mbf(P).
\end{align*}
Since $\partial S \in \Prm_{k}(\R^{d})$, we can appeal to \cite[Proposition 3.15]{BonicattoRindlerTurnbull26-I?} to obtain $Q \in \IPrm_{k+1}(\R^{d})$ with 
\begin{align*}
    \partial Q &= \partial P, & \Mbf(Q) &\leq (C+1) \cdot \Mbf(P).
\end{align*}
The result follows.
\end{proof}

It then follows from \cite[Proposition 5.4]{AlbertiMarchese23?} that the answer to \cite[Question 5.1]{AlbertiMarchese23?} is positive in the case $G := \R/\Z$, $\tilde{G} := \R$.

As a second application, we can complete the analysis of~\cite{BonicattoDelNinRindler25} and improve the main result~\cite[Corollary 8.5]{BonicattoDelNinRindler25} by replacing the $\FI^{\circ}$-absolute continuity requirement with mere $\FN^{\circ}$-absolute continuity in all dimensions; here, we refer the reader to~\cite{BonicattoDelNinRindler25} for the relevant notation:

\begin{corollary} Let $t \mapsto T_t \in \Irm_k(\R^d)$, $t \in [0,1]$, be a path that is absolutely continuous with respect to the normal filling norm $\FN^{\circ}$ and such that 
\[
  \partial T_t = 0, \; t\in [0,1] \qquad\text{and}\qquad \sup_{t\in[0,1]} \Mbf(T_t)<\infty.
\]
Let $S \in \Irm_{k+1}([0,1]\times \R^d)$ be the unique current with $\partial S \mvert {(0,1)\times \R^d}=0$, $S(t) = \pbf_*(S\vert_t) = T_t$ for $\Lcal^1$-a.e.\ $t \in [0,1]$, and $\mathrm{Var}(S; \cdot) = \FI^{\circ}\text{-}\mathrm{eV}(t \mapsto T_t; \cdot)$ given by \cite[Theorem~6.1]{BonicattoDelNinRindler25}. If $S$ additionally satisfies the \emph{negligible-criticality condition}
\begin{equation*}\tag{NC}
  \| S\| \mvert \mathrm{Crit}(S) = 0,  \qquad \mathrm{Crit}(S) := \bigl\{(t,x) \in [0,1] \times \R^d:  \nabla^S \tbf (t,x)= 0 \bigr\},
\end{equation*}
then there exists $b \in {\rm L}^1(\mathrm{d}t \otimes \|T_t\|)$ such that the \emph{geometric transport equation}
\[
  \frac{\dd}{\dd t} T_t + \Lcal_{b_t} T_t = 0
\]
holds in the sense of \cite[Section~3.2]{BonicattoDelNinRindler25}.
\end{corollary}

Finally, we discuss Theorem \ref{tm:SkeletalFIFN} in the context of integer programming; we again refer the reader to Section \ref{s:Skeletal} for the relevant notation. Take $T \in \ISrm_{k}(\R^{d})$ with $T = \partial R$ for some $R \in \Srm_{k+1}(\R^{d})$, as in the statement of Theorem \ref{tm:SkeletalFIFN}. Since $\#\{Q \in \Delta_{k}: T_{Q} \neq 0\} < \infty$, there is $L \in \N$ with $\supp T \subset [-L,L]^{d}$. We can then identify
\begin{align*}
    \{T \in \Srm_{k}(\R^{d}): \supp T \subset [-L,L]^{d}\} &\cong \R^{M},  \\
    \{R \in \Srm_{k+1}(\R^{d}): \supp R \subset [-L,L]^{d}\} &\cong \R^{N}.
\end{align*}
Under this identification, we can write $\partial$ as a matrix $\Theta \in \R^{M \times N}$ with entries in $\{0,\pm 1\}$ and we can write $T \in \Srm_{k}(\R^{d})$ as an integral vector $v \in \Z^{M}$. In fact, finding an optimal filling of $T$ over $\ISrm_{k+1}(\R^{d})$ corresponds to solving the following \textit{integer-linear program}:
\begin{align}\label{ILP}
    \text{minimise} \hspace{0.5em} \Vert x \Vert_{\ell^{1}} := \sum_{i=1}^{N} \vert x_{i} \vert \hspace{0.5em} \text{subject to} \hspace{0.5em} x \in \Z^{N}, \hspace{0.2em} \Theta x = v.
\end{align}
This is known as the Optimal Bounding Chain Problem (see for example the discussion after \cite[Theorem 1.4]{DunfieldHirani11}). If the matrix $\Theta$ is \textit{totally unimodular}, then it follows from \cite[Theorem 19.1]{Schrijver86} that the above program has the same optimal value as its \textit{linear relaxation}:
\begin{align}\label{LR}
    \text{minimise} \hspace{0.5em} \Vert x \Vert_{\ell^{1}} :=\sum_{i=1}^{N} \vert x_{i} \vert \hspace{0.5em} \text{subject to} \hspace{0.5em} x \in \R^{N}, \hspace{0.2em} \Theta x = v.
\end{align}
One can use \cite[Theorem 19.3]{Schrijver86} to deduce that $\Theta$ is totally unimodular in the cases $k \in \{0,d-1\}$, but this is not the case in general when $0 < k < d-1$. Nevertheless, we can use Theorem \ref{tm:SkeletalFIFN} to deduce a uniform bound on the ratio between the values of \eqref{ILP} and \eqref{LR} that is uniform in $L$:

\begin{corollary}\label{cr:IGControl} There is a constant $C>0$ (depending only on $k$ and $d$) such that
\begin{equation*}
    \min_{\substack{x\in\Z^{N} \\ \Theta x=v}}\|x\|_{\ell^1} \leq C\cdot\min_{\substack{x\in\R^{N} \\ \Theta x=v}}\|x\|_{\ell^1},
\end{equation*}
where $L$, $\Theta$, $v$ and $N$ are as above.
\end{corollary}

To prove Corollary \ref{cr:IGControl}, notice that, after applying a pushforward under the nearest-point projection $\pi: \R^{d} \to [-L,L]^{d}$, we can assume that any competitor $R \in \Srm_{k+1}(\R^{d})$ with $\partial R = T$ satisfies $\supp R \subset [-L,L]^{d}$ without loss of generality.

\subsection*{AI Declaration} Although the authors have been working to establish Theorem \ref{tm:SkeletalFIFN} for some time, an initial proof of Theorem \ref{tm:SkeletalFIFN} was obtained using a commercial AI model on 22nd November 2026. For completeness, the draft provided by the AI model is included as \texttt{FIFN\_by\_AI.pdf} in \cite{GHrepo}. The text of the present manuscript, however, was written manually. AI was also used to produce TikZ from hand-drawn figures, to check for typos, and to formally verify the results in LEAN (see below).

\subsection*{Formal Verification} Apart from the applications discussed above, all results presented in this paper have been formalised and verified in LEAN (see~\cite{GHrepo}), relative only to the three standard axioms \texttt{propext}, \texttt{Quot.sound}, and \texttt{Classical.choice}. Notably, the repository contains a formalisation of the $\nu = 2$ case of \cite[Theorem 1.2]{Young18} that does not require results from the David--Semmes theory of uniform rectifiability; this will be elaborated elsewhere.

\subsection*{Acknowledgements} The authors would like to thank Federico Renzi for connecting L.M. with the remaining authors, who were already working together on the same problem. L.M. would like to thank his supervisor, Camillo De Lellis, for introducing him to this problem and for his invaluable help and guidance. This project has received funding from the UKRI Frontier Research Guarantee (ERC guarantee) grant EP/Z000297/1 (ERC CONCENTRATE). L.G. acknowledges the support of Centro di Ricerca Matematica Ennio De Giorgi. L.M. was supported by the Gran Sasso Science Institute (GSSI). H.T.\ was supported by the Warwick Mathematics Institute Centre for Doctoral Training and the EPSRC grant EP/W524645/1. The authors have no relevant financial or non-financial interests to disclose.

\section{Skeletal Currents and Branching}\label{s:Skeletal}

In what follows, the constant $C > 0$ depends only on $k$ and $d$ but may change from line to line.

\subsection{Basic Definitions}\label{s:Defns} In what follows, we shall use $\Lambda(k,d)$ to denote the set of $k$-tuples $I=(i_{1},\dotsc,i_{k}) \in \{1,\dotsc,d\}^{k}$ with $i_{1} < \cdots < i_{k}$; given $I \in \Lambda(k,d)$, we set $e_{I} := e_{i_{1}} \wedge \cdots \wedge e_{i_{k}}$. 

For $z \in \Z^{d}$ and $I \in \Lambda(k,d)$, we define the following unit $k$-cube associated to $z$ and $I$:
\begin{align*}
    Q(z,I) := \bigg\{z + \sum_{j=1}^{k} t_{j}e_{i_{j}}: t \in [0,1]^{k}\bigg\}.
\end{align*}
We then define the collection of \textbf{standard $k$-cubes} as
\begin{align*}
    \Delta_{k} := \{Q(z,I): z \in \Z^{d}, \hspace{0.2em} I \in \Lambda(k,d)\}.
\end{align*}
Now take $Q \in \Delta_{k}$. We define $I(Q) \in \Lambda(k,d)$ so that $Q = Q(m,I(Q))$ for some $m \in \Z^{d}$ and set
\begin{align*}
    [\![Q]\!] := e_{I(Q)} \cdot \mathscr{H}^{k} \mvert Q.
\end{align*}
Notice that $[\![Q]\!]$ is an integral polyhedral $k$-chain with $\Mbf([\![Q]\!]) = \mathscr{H}^{k}(Q)$. 

We shall also need rescaled versions of the cubes defined above. Fix $\lambda > 0$. In what follows, we abuse notation and identify $\lambda$ with the homothety given by $x \mapsto \lambda x$ for $x \in \R^{d}$; we also suppress any subscripts involving $\lambda$ in the case $\lambda = 1$. We define
\begin{align*}
    \Delta_{k,\lambda} := \{\lambda(Q): Q \in \Delta_{k}\}.
\end{align*}
For $Q \in \Delta_{k}$, we set $[\![\lambda(Q)]\!] = \lambda_{*}[\![Q]\!]$ and $I(\lambda(Q))=I(Q)$. 

Now let $(G, \vert \cdot \vert)$ be a normed abelian group. A \textbf{$G$-valued skeletal $k$-current} (at scale $\lambda$) is a formal sum
\begin{align}\label{SkeletalDefn}
    T:=\sum_{Q \in \Delta_{k,\lambda}} T_{Q} \cdot [\![Q]\!]
\end{align}
where 
\begin{align*}
    \{T_{Q}: Q \in \Delta_{k,\lambda}\} &\subset G, &  \#\{Q \in \Delta_{k,\lambda}:T_{Q} \neq 0\} &< \infty.
\end{align*}
We use $\Srm_{k,\lambda}(\R^{d};G)$ to denote the space of $G$-valued skeletal $k$-currents at scale $\lambda$. Take $T \in \Srm_{k,\lambda}(\R^{d};G)$. For $Q \in \Delta_{k,\lambda}$, we shall use $T_{Q}$ to denote the coefficient of $Q$ in $T$ as in \eqref{SkeletalDefn}. We equip $\Srm_{k,\lambda}(\R^{d};G)$ with component-wise addition and define the \textbf{mass} of $T \in \Srm_{k,\lambda}(\R^{d};G)$ by setting
\begin{align*}
    \Mbf(T) := \sum_{Q \in \Delta_{k,\lambda}} \vert T_{Q} \vert \cdot \mathscr{H}^{k}(Q).
\end{align*}
In this way, $\Srm_{k,\lambda}(\R^{d};G)$ inherits the structure of a normed abelian group from $G$.

Now take $Q \in \Delta_{k+1,\lambda}$. Since $[\![Q]\!]$ is an integral polyhedral $(k+1)$-chain, we can compute $\partial[\![Q]\!]$ and obtain
\begin{align*}
    \partial[\![Q]\!] = \sum_{F \in \Delta_{k,\lambda}} \theta_{FQ} [\![F]\!]
\end{align*}
where, for $F \in \Delta_{k,\lambda}$, $\theta_{FQ} \in \{0,\pm 1\}$ is an incidence coefficient. Take $Q \in \Delta_{k+1,\lambda}$. We say that $F \in \Delta_{k,\lambda}$ is a \textbf{face} of $Q$ if $\theta_{FQ} \neq 0$; in this case, we write $F \prec Q$.

We now define the boundary of $R \in \Srm_{k+1,\lambda}(\R^{d};G)$ by setting
\begin{align}\label{SkeletalBdry}
    \partial R = \sum_{F \in \Delta_{k,\lambda}} \bigg(\sum_{Q \in \Delta_{k+1,\lambda}} \theta_{FQ}R_{Q}\bigg)[\![F]\!] \in \Srm_{k,\lambda}(\R^{d};G).
\end{align}
Here, and in what follows, we identify $0g=0$, $1g = g$, and $(-1)g=-g$ for $g \in G$. One can check that $\Srm_{\bullet,\lambda}(\R^{d};G)$ inherits the structure of a chain complex from $\Irm_{\bullet}(\R^{d})$. Since $Q \in \Delta_{k+1,\lambda}$ has $2(k+1)$ faces $F \in \Delta_{k,\lambda}$ with $\mathscr{H}^{k+1}(Q) = \lambda \cdot \mathscr{H}^{k}(F)$, we have

\begin{lemma}\label{lm:SkeletalBddBdry} Let $(G, \vert \cdot \vert)$ be a normed abelian group. Fix $\lambda > 0$ and take $R \in \Srm_{k+1,\lambda}(\R^{d};G)$. Then 
\begin{align*}
    \lambda \cdot \Mbf(\partial R) \leq 2(k+1)\cdot \Mbf(R).
\end{align*}
\end{lemma}

Take $\lambda > 0$. In the sequel, we shall abbreviate
\begin{align*}
    \Srm_{k,\lambda}(\R^{d}) &:= \Srm_{k,\lambda}(\R^{d};\R), & \ISrm_{k,\lambda}(\R^{d}) &:= \Srm_{k,\lambda}(\R^{d};\Z).
\end{align*} 
Furthermore, we shall identify $\Srm_{k,\lambda}(\R^{d})$ and $\ISrm_{k,\lambda}(\R^{d})$ as subsets of $\Nrm_{k}(\R^{d})$ and $\Irm_{k}(\R^{d})$ respectively. 

As in the introduction, we equip $\R/\Z$ with the unique norm $\vert \cdot \vert$ satisfying 
\begin{align*}
    \vert [t]\vert = \vert t\vert \hspace{1em} \text{for $t \in [-1/2,1/2]$}
\end{align*} 
and we shall use $[\cdot]: \R \to \R/\Z$ to denote the quotient map. Notice that $[\cdot]$ induces a chain map $\Srm_{\bullet,\lambda}(\R^{d}) \to \Srm_{\bullet,\lambda}(\R^{d};\R/\Z)$ where
\begin{align*}
    [T] := \sum_{Q \in \Delta_{k+1}} [T_{Q}] \cdot[\![Q]\!] \in \Srm_{k,\lambda}(\R^{d};\R/\Z) \hspace{1em} \text{for $T \in \Srm_{k,\lambda}(\R^{d})$}.
\end{align*}

Let $f: \R^{d} \to \R^{d}$ be Lipschitz and take $T \in \Srm_{k,\lambda}(\R^{d})$. Since $\Srm_{k,\lambda}(\R^{d}) \subset \Nrm_{k}(\R^{d})$, we can define the \textbf{pushforward} $f_{*}T \in \Nrm_{k}(\R^{d})$ of $T \in \Srm_{k,\lambda}(\R^{d})$ by $f$ via \cite[4.1.14]{Federer69book}. Take $\mu > 0$ and suppose that we additionally have 
\begin{align*}
    f_{*}\Srm_{k,\lambda}(\R^{d}) \subset \Srm_{k,\mu}(\R^{d}).
\end{align*}
Then one can use \cite[4.1.30]{Federer69book} to show that $f_{*}\ISrm_{k,\lambda}(\R^{d}) \subset \ISrm_{k,\mu}(\R^{d})$ and so we can define $f_{*}T$ for $T \in \Srm_{k,\lambda}(\R^{d};\R/\Z)$ by setting
\begin{align}\label{CirclePushforward}
    f_{*}T := [f_{*}\tilde{T}]
\end{align}
where we have chosen $\tilde{T} \in \Srm_{k,\lambda}(\R^{d};\R)$ so that $[\tilde{T}]=T$. 

\subsection{A Non-Branching Condition}\label{s:NonBranching} In what follows, we prove Theorem \ref{tm:CircleLifting} under an additional geometric condition: We say that an $R \in \Srm_{k+1}(\R^{d};\R/\Z)$ with $\partial R = 0$ is \textbf{non-branching} if
\begin{align}\label{NonBranching}
    \#\{Q \in \Delta_{k+1,\lambda}: \theta_{FQ}R_{Q} \neq 0\} \in \{0,2\} \hspace{1em} \text{for all $F \in \Delta_{k}$}.
\end{align}
Informally, $R$ is non-branching if and only if every $k$-face $F$ of a $(k+1)$-cube of $R$ is shared by exactly two $(k+1)$-cubes of $R$.

To see why this condition is useful, take $R \in \Srm_{k+1}(\R^{d};\R/\Z)$ with $\partial R = 0$ and suppose that $R$ is non-branching. For now, we shall additionally assume that 
\begin{align*}
    R_{Q} &\neq [1/2] \hspace{1em} \text{for $Q \in \Delta_{k+1}$}.
\end{align*}
In this case, we can lift $R$ to $\tilde{R} \in \Srm_{k+1}(\R^{d})$ by choosing $\tilde{R}_{Q}$ as the unique representative of $R_{Q}$ in $(-1/2,1/2)$; in particular, we have $[\tilde{R}_{Q}] = R_{Q}$ for $Q \in \Delta_{k+1}$ and it follows that $[\tilde{R}]=R$ and $\Mbf(\tilde{R}) = \Mbf(R)$. However, since $R$ is non-branching, we can now use \eqref{SkeletalBdry} and \eqref{NonBranching} to deduce that
\begin{align*}
    \vert (\partial\tilde{R})_{F}\vert \leq \sum_{Q} \vert \theta_{FQ}\tilde{R}_{Q} \vert =\sum_{Q: F \prec Q} \vert \tilde{R}_{Q}\vert < 1 \hspace{1em} \text{for $F \in \Delta_{k}$}.
\end{align*}
Since $\partial\tilde{R} \in \ISrm_{k}(\R^{d})$, we must have $(\partial\tilde{R})_{F} = 0$ for $F \in \Delta_{k}$ and so $\partial\tilde{R} = 0$. In particular, we obtain the conclusions \eqref{cc:CircleLifting} of Theorem \ref{tm:CircleLifting} in this case.

On the other hand, the failure of \eqref{NonBranching} is not the only obstruction to a simple proof of Theorem \ref{tm:CircleLifting}: To see this in the case $k=1$, take a closed non-orientable cubical surface $M \subset \R^{d}$ and define
\begin{align*}
    R := \sum_{Q: Q \subset M} [1/2] \cdot [\![Q]\!].
\end{align*}
One can use the fact that $M$ is a closed cubical surface to deduce that $\partial R = 0$ and that $R$ is non-branching, but the non-orientability of $M$ forces any na\"{i}ve lift $\tilde{R}$ of the form \eqref{NaiveLift} to have $\partial\tilde{R} \neq 0$. Nevertheless, in~\cite{Young18}, R.~Young constructs a lifting $\tilde{R}$ of $R$ satisfying the conclusions of Theorem \ref{tm:CircleLifting}. We shall now use this to resolve Theorem \ref{tm:CircleLifting} in the non-branching setting:

\begin{proposition}\label{pp:CircleLiftingNonBranching}  Take $R \in \Srm_{k+1}(\R^{d};\R/\Z)$ with $\partial R = 0$ and suppose that $R$ is non-branching. Then there is $\tilde{R} \in \Srm_{k+1}(\R^{d})$ with
\begin{align}\label{cc:CircleLiftingNonBranching}
    [\tilde{R}] &= R, & \partial \tilde{R} &= 0, & \Mbf(\tilde{R}) \leq C \cdot \Mbf(R),
\end{align}
where $C > 0$ depends only on $k$ and $d$.
\end{proposition}

\begin{proof} We start by decomposing $R$ as follows:
\begin{align*}
    Y &:= \sum_{Q: R_{Q}=[1/2]} R_{Q} \cdot [\![Q]\!], & Z := R - Y.
\end{align*}
It follows from \eqref{SkeletalBdry} that
\begin{align*}
    \partial Y = \sum_{F} \bigg(\sum_{Q:R_{Q}=[1/2]} \theta_{FQ}R_{Q}\bigg)[\![F]\!].
\end{align*}
Since $[1/2]=-[1/2]$ and \eqref{NonBranching} holds, we have $\partial Y = 0$ and thus $\partial Z = 0$. By construction, we have $Z_{Q} \neq [1/2]$ for $Q \in \Delta_{k+1}$; we can therefore work as in the preceding paragraphs to construct $\tilde{Z} \in \Srm_{k+1}(\R^{d})$ with
\begin{align*}
    [\tilde{Z}] &= Z, & \partial\tilde{Z} &= 0, & \Mbf(\tilde{Z}) = \Mbf(Z).
\end{align*}
On the other hand, since $Y_{Q} \in \{0,[1/2]\}$ for all $Q \in \Delta_{k+1}$, we can apply~\cite[Theorem 1.2]{Young18} with $\nu = 2$ (after identifying the subgroup $\{0,[1/2]\}$ of $\R/\Z$ with $\Z/2\Z$ via $[1/2] \mapsto 1$) to yield $\tilde{Y} \in \Srm_{k+1}(\R^{d})$ with
\begin{align*}
    [\tilde{Y}] &= Y, & \partial\tilde{Y} &= 0, & \Mbf(\tilde{Y}) \leq C \cdot \Mbf(Y).
\end{align*}
The result follows after setting $\tilde{R} := \tilde{Z} + \tilde{Y}$.
\end{proof}

\subsection{Branching}\label{s:Branching} Take $R \in \Srm_{k+1}(\R^{d};\R/\Z)$ with $\partial R = 0$. Since we cannot expect $R$ to be non-branching in general, we now work towards quantifying the total branching of $R$. To start, we define a subadditive weight $V: [0,\infty) \to \R$ via
\begin{align}\label{VDefn}
    V(t) &= \left\{\begin{array}{cl} t(1-t) & \text{for $0 \leq t\leq 1/2$}, \\
    1/4 & \text{otherwise.}
    \end{array}\right.
\end{align}
Now fix $F \in \Delta_{k}$. We define the \textbf{branching} of $R$ at $F$ as 
\begin{align}\label{LocalBranchingDefn}
    \Bbf_{F}(R) := \frac{1}{2} \sum_{Q: F \prec Q} V(\vert R_{Q} \vert) - V\bigg(\frac{1}{2}\sum_{Q:F \prec Q} \vert R_{Q} \vert\bigg).
\end{align}
We then define the \textbf{total branching} of $R$ as 
\begin{align}\label{TotalBranchingDefn}
    \Bbf(R) := \sum_{F} \Bbf_{F}(R) \cdot \Mbf([\![F]\!]).
\end{align}
The following result demonstrates that $\Bbf(R)$ does indeed measure the failure of $R$ to be non-branching:

\begin{lemma}\label{lm:BranchingToNonBranching} Take $R \in \Srm_{k+1}(\R^{d};\R/\Z)$ with $\partial R = 0$. Let $F \in \Delta_{k}$. Then $\Bbf_{F}(R) \geq 0$ and
\begin{align*}
    \Bbf_{F}(R) = 0 \hspace{1em} \iff \hspace{1em} \#\{Q: \theta_{FQ}R_Q \neq 0 \} \in \{0,2\}.
\end{align*}
In particular, $\Bbf(R) = 0$ if and only if $R$ is non-branching.
\end{lemma}

\begin{proof} We start by defining $g: [0,\infty) \to \R$ where
\begin{align*}
    g(t) &= \left\{\begin{array}{cl} V(t)/t & \text{if $t > 0$}, \\
    1 & \text{if $t=0$}.
    \end{array}\right.
\end{align*}
Notice that $g$ is strictly decreasing and that
\begin{align*}
    \Bbf_{F}(R) = \frac{1}{2}\sum_{Q: F \prec Q} \vert R_{Q} \vert\cdot \bigg(g(\vert R_{Q} \vert) - g\bigg(\frac{1}{2}\sum_{Q'
    :F \prec Q'} \vert R_{Q'} \vert\bigg)\bigg).
\end{align*}
Furthermore, for $Q \in \Delta_{k+1}$, we have $\theta_{FQ}R_{Q} \neq 0$ if and only if $F \prec Q$ and $R_{Q} \neq 0$; it follows that
\begin{align}\label{BranchingToNonBranching1}
    \Bbf_{F}(R) = \frac{1}{2}\sum_{Q} \vert \theta_{FQ} R_{Q} \vert\cdot \bigg(g(\vert R_{Q} \vert) - g\bigg(\frac{1}{2}\sum_{Q'
    :F \prec Q'} \vert R_{Q'} \vert\bigg)\bigg).
\end{align}

Now take $Q \in \Delta_{k+1}$ with $F \prec Q$. Since $(\partial R)_{F} = 0$, we can use \eqref{SkeletalBdry} to deduce that
\begin{align*}
    \theta_{FQ}R_{Q} = -\sum_{Q' \neq Q}\theta_{FQ'}R_{Q'}
\end{align*}
and so
\begin{align*}
    \vert R_{Q} \vert \leq \sum_{Q'\neq Q}\vert \theta_{FQ'}R_{Q'}\vert = \sum_{Q':F \prec Q'} \vert R_{Q'} \vert - \vert R_{Q} \vert.
\end{align*}
In particular, we have
\begin{align*}
    \vert R_{Q} \vert \leq \frac{1}{2} \sum_{Q': F \prec Q'} \vert R_{Q'} \vert.
\end{align*}
We then use \eqref{BranchingToNonBranching1} and the fact that $g$ is decreasing to deduce that $\Bbf_{F}(R) \geq 0$. 

Suppose that $\Bbf_{F}(R) = 0$. Then it follows from \eqref{BranchingToNonBranching1} and the injectivity of $g$ that
\begin{align}\label{BranchingToNonBranching2}
    \vert R_{Q} \vert = \frac{1}{2}\sum_{Q':F \prec Q'}\vert R_{Q'} \vert \hspace{1em} \text{for $Q \in \Delta_{k+1}$ with $\theta_{FQ}R_{Q} \neq 0$}.
\end{align}
It follows that
\begin{align}\label{BranchingToNonBranching3}
    \sum_{Q: F \prec Q} \vert R_{Q} \vert = \sum_{Q: \theta_{FQ}R_{Q} \neq 0} \vert R_{Q} \vert = \frac{\#\{Q: \theta_{FQ}R_{Q} \neq 0\}}{2} \cdot \sum_{Q':F \prec Q'} \vert R_{Q'}\vert.
\end{align}
If the left-hand side of \eqref{BranchingToNonBranching3} vanishes, then $\#\{Q:\theta_{FQ}R_{Q} \neq 0\} = 0$; otherwise, we must have $\#\{Q:\theta_{FQ}R_{Q} \neq 0\} = 2$.

Finally, suppose that $\#\{Q: \theta_{FQ}R_{Q} \neq 0\} \in \{0,2\}$. If $\#\{Q: \theta_{FQ}R_{Q} \neq 0\} = 0$, then we immediately obtain $\Bbf_{F}(R) = 0$. Otherwise, we must have \eqref{BranchingToNonBranching2} and it follows from \eqref{BranchingToNonBranching1} that $\Bbf_{F}(R) = 0$.
\end{proof}

Notice that, to obtain the qualitative characterisation of Lemma \ref{lm:BranchingToNonBranching}, we need only assume that $V(0)=0$ and that $t \mapsto V(t)/t$ is strictly decreasing on $(0,\infty)$. In the sequel, we shall also need the concavity and monotonicity of $V$ in Section \ref{s:BranchingUnderCoarsening}, and in Section \ref{s:Rounding} we shall need an estimate of the form 
\begin{align*}
    V(t_{1})+V(t_{2})-V(t_{1}+t_{2}) \geq Ct_{1}t_{2} \hspace{1em} \text{for $t_{1},t_{2} \geq 0$ with $t_{1}+t_{2} \leq 1$}.
\end{align*}

Now take $\lambda > 0$. In Section \ref{s:CircleLifting}, we shall also need to consider the branching of $R \in \Srm_{k+1,\lambda}(\R^{d};\R/\Z)$ with $\partial R = 0$; in this case, the definitions \eqref{LocalBranchingDefn} and \eqref{TotalBranchingDefn} extend naturally. We also define the \textbf{$V$-mass} of $R \in \Srm_{k+1,\lambda}(\R^{d};\R/\Z)$ as follows:
\begin{align*}
    \Mbf_{V}(R) := \sum_{Q} V(\vert R_{Q} \vert) \cdot \mathscr{H}^{k+1}(Q).
\end{align*}
We end this section with an estimate which is analogous to Lemma \ref{lm:SkeletalBddBdry}:

\begin{lemma}\label{lm:BranchingByMass} Fix $\lambda > 0$ and take $R \in \Srm_{k+1,\lambda}(\R^{d};\R/\Z)$ with $\partial R = 0$. Then
\begin{align*}
    \lambda \cdot \Bbf(R) \leq (k+1) \cdot \Mbf_{V}(R). 
\end{align*}
\end{lemma}

\begin{proof} We start by estimating as follows:
\begin{align*}
    \Bbf(R) &= \sum_{F} \mathscr{H}^{k}(F) \bigg(\frac{1}{2}\sum_{Q: F \prec Q} V(\vert R_{Q} \vert) - V\bigg(\frac{1}{2}\sum_{Q:F \prec Q} \vert R_{Q} \vert\bigg)\bigg) \\
    &= \frac{1}{2}\sum_{Q} V(\vert R _{Q} \vert) \sum_{F: F \prec Q} \mathscr{H}^{k}(F) - \sum_{F} \mathscr{H}^{k}(F) \cdot V\bigg(\frac{1}{2}\sum_{Q:F \prec Q} \vert R_{Q} \vert\bigg) \\
    &\leq \frac{1}{2}\sum_{Q} V(\vert R _{Q} \vert) \sum_{F: F \prec Q} \mathscr{H}^{k}(F).
\end{align*}
Since $Q \in \Delta_{k+1,\lambda}$ has $2(k+1)$ faces $F \in \Delta_{k,\lambda}$ with $\mathscr{H}^{k+1}(Q) = \lambda \cdot \mathscr{H}^{k}(F)$, we have
\begin{align*}
    \Bbf(R) \leq \frac{(k+1)}{\lambda}\cdot \sum_{Q} V(\vert R _{Q} \vert) \cdot\mathscr{H}^{k+1}(Q) = \frac{k+1}{\lambda}\cdot \Mbf_{V}(R)
\end{align*}
The result follows.
\end{proof}

\section{Proof of Theorem \ref{tm:CircleLifting}}\label{s:CircleLifting}

Take $R \in \Srm_{k+1}(\R^{d};\R/\Z)$ with $\partial R = 0$. In the proof of Proposition \ref{pp:CircleLiftingNonBranching}, recall that the non-branching assumption \eqref{NonBranching} allowed us to easily lift the current $Z$ in the decomposition
\begin{align*}
     Y &:= \sum_{Q: R_{Q}=[1/2]} R_{Q} \cdot [\![Q]\!], & Z := R - Y
\end{align*}
to $\tilde{Z} \in \Srm_{k+1}(\R^{d})$ with 
\begin{align*}
    [\tilde{Z}] &= Z, & \partial\tilde{Z} &= 0, & \Mbf(\tilde{Z}) &= \Mbf(Z).
\end{align*}
Without the non-branching assumption, we cannot rely on the above decomposition. Instead, we shall directly construct $\tilde{Z} \in \Srm_{k+1}(\R^{d})$ so that $R-[\tilde{Z}]$ has coefficients in $\{0,[1/2]\}$:

\begin{proposition}\label{pp:CircleToHalfIntegral} Take $R \in \Srm_{k+1}(\R^{d};\R/\Z)$ with $\partial R = 0$. Then there is $\tilde{Z} \in \Srm_{k+1}(\R^{d})$ such that $R-[\tilde{Z}]$ has coefficients in $\{0,[1/2]\}$ and
\begin{align}\label{cc:CircleToHalfIntegral}
    \partial \tilde{Z} &= 0, & \Mbf(\tilde{Z}) &\leq C \cdot \Mbf(R)
\end{align}
where $C > 0$ depends only on $k$ and $d$.
\end{proposition}

Given Proposition \ref{pp:CircleToHalfIntegral}, we can establish Theorem \ref{tm:CircleLifting} by working as in the proof of Proposition \ref{pp:CircleLiftingNonBranching}:

\begin{proof}[Proof of Theorem \ref{tm:CircleLifting}] We start by using Proposition \ref{pp:CircleToHalfIntegral} to deduce that there is $\tilde{Z} \in \Srm_{k+1}(\R^{d})$ such that $Y:=R - [\tilde{Z}]$ has coefficients in $\{0,[1/2]\}$ and \eqref{cc:CircleToHalfIntegral} holds. Identifying the subgroup $\{0,[1/2]\}$ of $\R/\Z$ with $\Z/2\Z$ via $[1/2] \mapsto 1$, we can apply~\cite[Theorem 1.2]{Young18} with $\nu = 2$ to yield $\tilde{Y} \in \Srm_{k+1}(\R^{d})$ with
\begin{align*}
    [\tilde{Y}] &= Y, & \partial\tilde{Y} &= 0, & \Mbf(\tilde{Y}) \leq C \cdot \Mbf(Y).
\end{align*}
The result follows after setting $\tilde{R} := \tilde{Z} + \tilde{Y}$.
\end{proof}

In what follows, we shall prove Proposition \ref{pp:CircleToHalfIntegral}.

\subsection{Half-Integral Rounding}\label{s:Rounding} Take $A: \R/\Z \to \R$ with $A(0)=0$ and suppose that 
\begin{align}\label{HalfIntegral1}
    x-[A(x)] \in \{0,[1/2]\} \hspace{1em} \text{for $x \in \R/\Z$}.
\end{align}
Take $R \in \Srm_{k+1}(\R^{d};\R/\Z)$ with $\partial R = 0$. If we set
\begin{align*}
    A(R) := \sum_{Q} A(R_{Q}) \cdot [\![Q]\!] \in \Srm_{k+1}(\R^{d}),
\end{align*}
then the assumption \eqref{HalfIntegral1} ensures that $R-[A(R)]$ has coefficients in $\{0,[1/2]\}$. To establish Proposition \ref{pp:CircleToHalfIntegral} with $\tilde{Z}=A(R)$, we must ensure that $\partial A(R) = 0$ and that $\Mbf(A(R)) \leq C \cdot \Mbf(R)$. In what follows, we give a procedure for constructing a map $A$ satisfying \eqref{HalfIntegral1} such that $\Mbf(\partial A(R)) \leq C \cdot \Bbf(R)$ and $\Mbf(A(R)) \leq C \cdot \Mbf(R)$; in particular, we do not ensure that $\partial A(R) = 0$ but we control $\Mbf(\partial A(R))$ via branching.

We start by looking for local conditions: In particular, we should have $\vert A(R_{Q}) \vert \leq C \cdot \vert R_{Q} \vert$ for $Q \in \Delta_{k+1}$ and
\begin{align}\label{BdryByBranching}
    \vert (\partial A(R))_{F} \vert \leq C \cdot \Bbf_{F}(R) \hspace{1em} \text{for $F \in \Delta_{k}$}.
\end{align}
In particular, for $F \in \Delta_{k}$, we should require $(\partial A(R))_{F} = 0$ whenever $\Bbf_{F}(R) = 0$. This is the case if $A$ is \emph{odd}.

To see this, take $F \in \Delta_{k}$ and suppose that $\Bbf_{F}(R) = 0$. It follows from Lemma \ref{lm:BranchingToNonBranching} that $\#\{Q:\theta_{FQ}R_{Q} \neq 0\} \in \{0,2\}$. On the other hand, we can use \eqref{SkeletalBdry} and the oddness of $A$ to deduce that
\begin{align}\label{OddMotivation}
    (\partial A(R))_{F} = \sum_{Q: F \prec Q} \theta_{FQ}A(R_{Q}) = \sum_{Q: F \prec Q} A(\theta_{FQ}R_{Q}).
\end{align}
If $\#\{Q:\theta_{FQ}R_{Q} \neq 0\} = 0$, then it follows immediately from \eqref{OddMotivation} that $(\partial A(R))_{F} = 0$. Otherwise, write $\{Q:\theta_{FQ}R_{Q} \neq 0\} = \{Q_{1},Q_{2}\}$. Since $(\partial R)_{F} = 0$, we can use \eqref{SkeletalBdry} to deduce that $\theta_{FQ_{1}}R_{Q_{1}} = -\theta_{FQ_{2}}R_{Q_{2}}$; we then use the oddness of $A$ and \eqref{OddMotivation} to deduce that
\begin{align*}
    (\partial A(R))_{F} = A(\theta_{FQ_{1}}R_{Q_{1}}) + A(-\theta_{FQ_{1}}R_{Q_{1}}) = 0.
\end{align*}
Notice that an odd map $A: \R/\Z \to \R$ must satisfy both $A(0)=0$ and $A([1/2]) = 0$. Since we also require $x-[A(x)] \in \{0,[1/2]\}$, $A$ cannot be continuous. However, specifying the locations of discontinuities a priori may increase $\vert(\partial A(R))_{F}\vert$ for some $F \in \Delta_{k}$ with $\Bbf_{F}(R) \neq 0$ unnecessarily. We therefore consider a \emph{family} of rounding maps which we now define.

Take $s \in [1/8,3/8]$. We define $A_{s}: \R/\Z \to \R$ so that, for $t \in [-1/2,1/2]$,
\begin{align*}
    A_{s}([t]) &= \left\{\begin{array}{cl} t+1/2 & \text{for $-1/2 \leq t < -s$}, \\
    t & \text{for $-s \leq t \leq s$}, \\
    t-1/2 & \text{for $s < t \leq 1/2$}.
    \end{array}\right.
\end{align*}

Notice that $A_{s}$ is odd and that $x-[A_{s}(x)] \in \{0,[1/2]\}$ for $x \in \R/\Z$ as required. We now define
\begin{align}\label{AdjustUnitScale}
    A_{s}(R) := \sum_{Q} A_{s}(R_{Q}) \cdot [\![Q]\!] \in \Srm_{k+1}(\R^{d}).
\end{align}
One can check that $\vert A_{s}(x) \vert \leq 3 \vert x \vert$ for $x \in \R/\Z$ and so 
\begin{align}\label{AdjustMass}
    \Mbf(A_{s}(R)) \leq 3 \cdot \Mbf(R). 
\end{align}
To establish an estimate on $\Mbf(\partial A_{s}(R))$, we shall need the following lemma:

\begin{lemma}\label{lm:AverageRoundings} Fix $M \in \N$ and take $\{x_{i}\}_{i=1}^{M} \subset \R/\Z$. Then
\begin{align*}
    \hint_{1/8}^{3/8} \bigg\vert \sum_{i=1}^{M} A_{s}(x_{i}) - A_{s}\bigg(\sum_{i=1}^{M} x_{i}\bigg) \bigg\vert \dd s \leq 8\bigg(\sum_{i=1}^{M} V(\vert x_{i} \vert) - V\bigg(\bigg\vert \sum_{i=1}^{M} x_{i} \bigg\vert\bigg)\bigg).
\end{align*}
\end{lemma}

\begin{proof} We shall consider the case $M=2$; the general case follows via induction. Take $t_{1},t_{2} \in [0,1]$ with $x_{1}=[t_{1}]$ and $x_{2}=[t_{2}]$. Without loss of generality, we can assume that $0 \leq t_{1} \leq t_{2}$ and that $t_{1}+t_{2} \leq 1$. Notice that the estimate is immediate in the case that $t_{1} = 0$, so we shall also assume that $t_{1} \neq 0$. Notice that
\begin{align*}
    A_{s}([t]) &= \left\{\begin{array}{cl} t & \text{for $0 \leq t \leq s$}, \\
    t - 1/2 & \text{for $s < t < 1-s$}, \\
    t - 1 & \text{for $1-s \leq t \leq 1$},
    \end{array}\right.
\end{align*}
and so, for $t \in [0,1]$, we have
\begin{align*}
    A_{s}([t]) &= t - \frac{N_{s}(t)}{2} \hspace{1em} \text{where $N_{s} = \mathbf{1}_{(s,1]} + \mathbf{1}_{[1-s,1]}$}.
\end{align*}
Take $t \in [0,1]$. Since $N_{s}(t) = \#([0,t] \cap \{1-s,s\})$ for $\mathscr{L}^{1}$-a.e. $s \in [1/8,3/8]$, we can estimate
\begin{equation}\label{AverageRoundings1}
\begin{aligned}
    \hint_{1/8}^{3/8} \vert &A_{s}(x_{1}) + A_{s}(x_{2})-A_{s}(x_{1}+x_{2}) \vert \dd s \\
    &= 2 \int_{1/8}^{3/8} \vert N_{s}(t_{1}+t_{2}) - N_{s}(t_{1}) - N_{s}(t_{2}) \vert \dd s \\
    &\leq 2 \int_{1/8}^{3/8} \#([t_{2},t_{1}+t_{2}] \cap \{s,1-s\}) + \#([0,t_{1}] \cap \{s,1-s\}) \dd s.
\end{aligned}
\end{equation}
Notice that, for all Borel $E \subset [0,1]$, we have
\begin{align}\label{AverageRoundings2}
    \int_{1/8}^{3/8} \#(E \cap \{s,1-s\}) \dd s = \int_{1/8}^{3/8} \mathbf{1}_{E}(s) \dd s + \int_{5/8}^{7/8} \mathbf{1}_{E}(s) \dd s \leq \mathscr{L}^{1}(E \cap [1/8,1]).
\end{align}
Combining \eqref{AverageRoundings1} and \eqref{AverageRoundings2} yields
\begin{equation}\label{AverageRoundings3}
\begin{aligned}
    \hint_{1/8}^{3/8} \vert &A_{s}(x_{1}) + A_{s}(x_{2})-A_{s}(x_{1}+x_{2}) \vert \dd s \\
    &\leq 2\bigg(\int_{t_{2}}^{t_{1}+t_{2}} \mathbf{1}_{[1/8,1]}(r) \dd r + \int_{0}^{t_{1}} \mathbf{1}_{[1/8,1]}(r) \dd r\bigg) \\
    &\leq 2\int_{0}^{t_{1}} \mathbf{1}_{[1/8,\infty)}(r) + \mathbf{1}_{[1/8,\infty)}(t_{2}+r) \dd r.
\end{aligned}
\end{equation}
Since $t_{1} \leq t_{2}$ and the map $r \mapsto \mathbf{1}_{[1/8,\infty)}(r) + \mathbf{1}_{[1/8,\infty)}(t_{2}+r)$ is non-decreasing, we have
\begin{equation}\label{AverageRoundings4}
\begin{aligned}
    \frac{1}{t_{1}}\int_{0}^{t_{1}} \mathbf{1}_{[1/8,\infty)}(r) + \mathbf{1}_{[1/8,\infty)}(t_{2}+r) \dd r &\leq \frac{1}{t_{2}} \int_{0}^{t_{2}} \mathbf{1}_{[1/8,\infty)}(r) + \mathbf{1}_{[1/8,\infty)} (t_{2}+r) \dd r \\
    &= \frac{1}{t_{2}} \int_{0}^{2t_{2}} \mathbf{1}_{[1/8,\infty)}(r) \dd r \\
    &= \frac{1}{t_{2}} \cdot \max\{0,2t_{2}-1/8\}.
\end{aligned}
\end{equation}
Combining \eqref{AverageRoundings3} and \eqref{AverageRoundings4} yields
\begin{align*}
    \hint_{1/8}^{3/8} \vert A_{s}(x_{1}) + A_{s}(x_{2})-A_{s}(x_{1}+x_{2}) \vert \dd s \leq \frac{2t_{1}}{t_{2}} \cdot \max\{0,2t_{2}-1/8\} \leq 16t_{1}t_{2}.
\end{align*}
The result follows since $V(|x_{1}|)+V(|x_{2}|)-V(|x_{1}+x_{2}|) = 2t_{1}t_{2}$.
\end{proof}

In what follows, we shall need to round scaled versions of skeletal currents. To this end, fix $\lambda > 0$ and take $R \in \Srm_{k+1,\lambda}(\R^{d};\R/\Z)$ with $\partial R = 0$. For $s \in [1/8,3/8]$, we define $A_{s}(R)$ in an analogous way to \eqref{AdjustUnitScale} as follows:
\begin{align}\label{AdjustSkeletal}
    A_{s}(R) := \sum_{Q} A_{s}(R_{Q}) \cdot [\![Q]\!] \in \Srm_{k+1,\lambda}(\R^{d}).
\end{align}
We now use Lemma \ref{lm:AverageRoundings} to obtain an averaged version of \eqref{BdryByBranching}:

\begin{lemma}\label{lm:BdryByBranching} Fix $\lambda > 0$ and take $R \in \Srm_{k+1,\lambda}(\R^{d};\R/\Z)$ with $\partial R = 0$. Then
\begin{align}\label{cc:BdryByBranching1}
    \hint_{1/8}^{3/8} \vert (\partial A_{s}(R))_{F}\vert \dd s &\leq 16\cdot \Bbf_{F}(R) \hspace{1em} \text{for $F \in \Delta_{k,\lambda}$}.
\end{align}
In particular, we have
\begin{align}\label{cc:BdryByBranching2}
    \hint_{1/8}^{3/8} \Mbf(\partial A_{s}(R)) \dd s &\leq 16\cdot \Bbf(R).
\end{align}
\end{lemma}

\begin{proof} Take $F \in \Delta_{k,\lambda}$. Since $\partial R = 0$, we can use \eqref{SkeletalBdry} to deduce that
\begin{align*}
    \sum_{Q}\theta_{FQ}R_{Q} = (\partial R)_{F}= 0.
\end{align*}
For $Q \in \Delta_{k+1,\lambda}$, take $t_{Q} \in [-1/2,1/2]$ with $\theta_{FQ}R_{Q}=[t_{Q}]$ and notice that $\vert t_{Q} \vert = \vert \theta_{FQ}R_{Q} \vert$. First suppose that 
\begin{align}\label{BdryByBranchingCase1}
    \vert \partial R \vert_{F} := \sum_{Q} \vert \theta_{FQ} R_{Q} \vert < 1. 
\end{align}
In this case, we decompose $(\partial R)_{F}$ into the following non-negative quantities:
\begin{align*}
    (\partial R)^{+}_{F} &:= \sum_{Q: t_{Q} > 0} t_{Q}, & (\partial R)^{-}_{F} &:= -\sum_{Q: t_{Q} < 0} t_{Q}
\end{align*}
Notice that 
\begin{align*}
    [(\partial R)^{+}_{F}-(\partial R)^{-}_{F}] &= (\partial R)_{F}, & (\partial R)^{+}_{F}+(\partial R)^{-}_{F} = \vert \partial R \vert_{F} < 1
\end{align*}
and so we must have $(\partial R)^{+}_{F}-(\partial R)^{-}_{F} = 0$. In particular,
\begin{align}\label{BdryByBranching1}
    (\partial R)^{+}_{F}=(\partial R)^{-}_{F} = \frac{1}{2}\vert \partial R \vert_{F}.
\end{align}
Now take $s \in [1/8,3/8]$. Since $A_{s}$ is odd and \eqref{BdryByBranching1} holds, we have
\begin{equation}\label{BdryByBranching2}
\begin{aligned}
    (\partial A_{s}(R))_{F} &= \bigg(\sum_{Q: t_{Q} > 0}A_{s}(\theta_{FQ}R_{Q}) - A_{s}\bigg(\sum_{Q:t_{Q} > 0} \theta_{FQ}R_{Q}\bigg)\bigg) \\
    &+\bigg(\sum_{Q: t_{Q} < 0}A_{s}(\theta_{FQ}R_{Q}) -  A_{s}\bigg(\sum_{Q:t_{Q} < 0} \theta_{FQ}R_{Q}\bigg)\bigg).
\end{aligned}
\end{equation}
Applying Lemma \ref{lm:AverageRoundings} to each of the differences in \eqref{BdryByBranching2} yields \eqref{cc:BdryByBranching1}.

Now suppose that $\vert \partial R \vert_{F} \geq 1$. In this case, we start by estimating directly; since $\vert A_{s}([t])\vert \leq 4t(1-2t)$ for $0 \leq t \leq 1/2$, we have
\begin{equation}\label{BdryByBranching3}
\begin{aligned}
    \hint_{1/8}^{3/8} \vert(\partial A_{s}(R))_{F} \vert \dd s &\leq 4\sum_{Q}\vert \theta_{FQ}R_{Q} \vert(1-2\vert \theta_{FQ}R_{Q} \vert).
\end{aligned}
\end{equation}
On the other hand, we have
\begin{equation}\label{BdryByBranching4}
\begin{aligned}
    \Bbf_{F}(R) &= \frac{1}{2}\sum_{Q}V(\vert \theta_{FQ}R_{Q} \vert) - V\bigg(\frac{1}{2}\sum_{Q}\vert \theta_{FQ}R_{Q} \vert\bigg) \\
    &= \frac{1}{2}\sum_{Q}\vert \theta_{FQ}R_{Q} \vert(1-\vert \theta_{FQ}R_{Q} \vert) - \frac{1}{4} \\
    &= \frac{1}{4}\bigg(\sum_{Q} \vert \theta_{FQ}R_{Q} \vert(1-2\vert \theta_{FQ}R_{Q} \vert) + \sum_{Q} \vert \theta_{FQ}R_{Q}\vert - 1\bigg) \\
    &\geq \frac{1}{4}\sum_{Q}\vert \theta_{FQ}R_{Q} \vert(1-2\vert \theta_{FQ}R_{Q} \vert).
\end{aligned}
\end{equation}
We then obtain \eqref{cc:BdryByBranching1} after combining \eqref{BdryByBranching3} and \eqref{BdryByBranching4}. The result follows.
\end{proof}

\subsection{Coarsening}\label{s:Coarsenings} Take $R \in \Srm_{k+1}(\R^{d};\R/\Z)$ with $\partial R = 0$. For $s \in [1/8,3/8]$, recall that $A_{s}(R) \in \Srm_{k+1}(\R^{d})$ satisfies $\Mbf(A_{s}(R)) \leq 3 \cdot \Mbf(R)$ and has the property that $R-[A_{s}(R)]$ has coefficients in $\{0,[1/2]\}$. Although we cannot ensure that $\partial A_{s}(R) = 0$, we can use Lemma \ref{lm:BdryByBranching} to deduce that there is $s \in [1/8,3/8]$ with 
\begin{align}\label{BdryAdjustByBranching}
    \Mbf(\partial A_{s}(R)) \leq 16 \cdot \Bbf(R).
\end{align}
Take $s \in [1/8,3/8]$ satisfying \eqref{BdryAdjustByBranching}. To rectify the boundary error produced by rounding $R$, we can use an isoperimetric inequality to deduce that there is $X \in \Srm_{k+1}(\R^{d})$ with $2\cdot X \in \ISrm_{k+1}(\R^{d})$ and
\begin{align}\label{Isoperimetric}
    \partial X &= \partial A_{s}(R), & \Mbf(X) &\leq C \cdot \Mbf(\partial A_{s}(R))^{(k+1)/k}.
\end{align}
Here, we have used the fact that $2\cdot \partial A_{s}(R) \in \ISrm_{k}(\R^{d})$. Set $\tilde{Z} := A_{s}(R)-X$. Then $R-[\tilde{Z}]$ has coefficients in $\{0,[1/2]\}$ and $\partial\tilde{Z} = 0$, but the bound on $\Mbf(\tilde{Z})$ is superlinear: Combining \eqref{BdryAdjustByBranching}, \eqref{Isoperimetric}, Lemma \ref{lm:BranchingByMass}, and the fact that $V(t) \leq \vert t \vert$ for $t \in \R$ yields
\begin{align*}
    \Mbf(\tilde{Z}) \leq C(\Mbf(R)+\Mbf(R)^{(k+1)/k}).
\end{align*}
In what follows, we shall conduct a multiscale argument in the spirit of~\cite[Section 4]{Young18} to fill $\partial A_{s}(R)$ more carefully. 

Fix $j \in \N_{0}$. For $\delta \in \{0,1\}$, let $\Gamma_{j,\delta} : \R \to \R$ be the unique non-decreasing piecewise affine map satisfying
\begin{align*}
    \Gamma_{j,\delta}(2^{j}\cdot t) &= 2^{j+1} \cdot \bigg\lfloor\frac{t+\delta}{2}\bigg\rfloor \hspace{1em} \text{for $t \in \Z$}, & \Lip(\Gamma_{j,\delta}) \leq 2.
\end{align*}
Let $i \in \{1,\dotsc,d\}$ and take $\delta \in \{0,1\}^{i}$. We define $\Gamma_{j,\delta}: \R^{d} \to \R^{d}$ where
\begin{align}\label{PartialCoarsenings}
     \Gamma_{j,\delta} := \Gamma_{j,\delta_{1}} \times \cdots \times \Gamma_{j,\delta_{i}} \times \mathrm{id}_{\R^{d-i}}.
\end{align}
We also set $\Gamma_{j,\varnothing} := \mathrm{id}_{\R^{d}}$ and make the identification $\{0,1\}^{0} \cong \{\varnothing\}$. One can check that
\begin{align*}
    (\Gamma_{j,\delta})_{*}\Srm_{k,2^{j}}(\R^{d}) \subset \Srm_{k,2^{j}}(\R^{d}) \hspace{1em} \text{for $\delta \in \{0,1\}^{i}$}.
\end{align*}
In fact, in the case $i=d$, we have 
\begin{align*}
    (\Gamma_{j,\delta})_{*}\Srm_{k,2^{j}}(\R^{d}) \subset \Srm_{k,2^{j+1}}(\R^{d}) \hspace{1em} \text{for $\delta \in \{0,1\}^{d}$}.
\end{align*}
We therefore say that $\Gamma_{j,\delta}$ is the \textbf{$(j,\delta)$-coarsening map} for $\delta \in \{0,1\}^{d}$.

Take $\delta \in \{0,1\}^{d}$. We set
\begin{align*}
    \delta\vert_{0} &= \varnothing \in \{0,1\}^{0}, & \delta\vert_{i} &:= (\delta_{1},\dotsc,\delta_{i}) \in \{0,1\}^{i} \hspace{1em} \text{for $i \in \{1,\dotsc,d\}$}.
\end{align*}
We shall use $H_{j,\delta}: [0,1] \times \R^{d} \to \R^{d}$ to denote the coordinate-wise homotopy between $\mathrm{id}_{\R^{d}}$ and $\Gamma_{j,\delta}$. In particular, for $i \in \{1,\dotsc,d\}$, we set
\begin{align*}
    H_{j,\delta}(t,x) = H_{j,\delta}^{i}(dt-i+1,x) \hspace{1em} \text{for $(t,x) \in \bigg[\frac{i-1}{d},\frac{i}{d}\bigg] \times \R^{d}$}
\end{align*}
where $H_{j,\delta}^{i}: [0,1] \times \R^{d} \to \R^{d}$ is the affine homotopy between $\Gamma_{j,\delta \vert_{i-1}}$ and $\Gamma_{j,\delta \vert_{i}}$. One can check that
\begin{align*}
    (H_{j,\delta})_{*}([\![0,1]\!] \times T) \in \Srm_{k+1,2^{j}}(\R^{d}) \hspace{1em} \text{for $T \in \Srm_{k,2^{j}}(\R^{d})$}.
\end{align*}
Notice that this is not the case for the affine homotopy between $\mathrm{id}_{\R^{d}}$ and $\Gamma_{j,\delta}$ in general.

Now take $G \in \{\R,\R/\Z\}$. Fix $N \in \N$ and take a \textbf{history} $\sigma = (\sigma^{(0)},\dotsc,\sigma^{(N-1)}) \in \{0,1\}^{dN}$. We now use the coarsenings defined above at $\sigma^{(j)}$ for $j \in \{0,\dotsc,N-1\}$ to obtain a multiscale decomposition of $R \in \Srm_{k+1}(\R^{d};G)$ corresponding to $\sigma$ by setting
\begin{align}\label{Coarsenings}
    R_{0,\sigma} &:= R, & R_{j+1,\sigma} := (\Gamma_{j,\sigma^{(j)}} \circ \cdots \circ \Gamma_{0,\sigma^{(0)}})_{*}R \hspace{1em} \text{for $j \in \{0,\dotsc,N-1\}$}.
\end{align}
Here, we recall \eqref{CirclePushforward} for the case $G = \R/\Z$. Notice that
\begin{align*}
    R_{j,\sigma} \in \Srm_{k+1,2^{j}}(\R^{d};G) \hspace{1em} \text{for $j \in \{0,\dotsc,N\}$}.
\end{align*}

Take $j \in \N_{0}$ and let $\delta \in \{0,1\}^{d}$. The coarsening map $\Gamma_{j,\delta}$ is more well-behaved than the multiscale deformation map constructed in~\cite[Lemma 2.5]{Young18} in the sense that there is a coefficient formula: For $R \in \Srm_{k+1,2^{j}}(\R^{d};G)$, we have
\begin{align}\label{CoarseningCoords}
    ((\Gamma_{j,\delta})_{*}R)_{Q'} = \sum_{Q: \Gamma_{j,\delta}(Q)=Q'} R_{Q} \hspace{1em} \text{for $Q' \in \Delta_{k+1,2^{j+1}}$}.
\end{align}
Here, we have omitted the condition that $Q \in \Delta_{k+1,2^{j}}$ for the sake of readability. In what follows, we shall often omit the scale from notation and simply refer to cubes before and after coarsening as \emph{fine} and \emph{coarse} respectively; we shall use $Q,Q'$ and $F,F'$ to denote $(k+1)$-cubes and $k$-faces at fine and coarse scales unless otherwise specified.

Now fix $N \in \N$, take $\sigma \in \{0,1\}^{dN}$, and let $R \in \Srm_{k+1}(\R^{d};G)$. Although the coarsening maps are much easier to construct than the multiscale deformation map of~\cite[Lemma 2.5]{Young18}, the masses of the elements of the sequence $(R_{0,\sigma},\dotsc,R_{N,\sigma})$ are not well-behaved: In general, we can only ensure that
\begin{align*}
    \Mbf(R_{j,\sigma}) \leq 2^{j(k+1)}\cdot \Mbf(R) \hspace{1em} \text{for $j \in \{1,\dotsc,N\}$}.
\end{align*}
Nevertheless, if we \emph{average} over possible histories, then we can ensure control of the mass along a positive proportion of histories using the following observation:

\begin{lemma}\label{lm:CoarseningAverageCubes} Fix $j \in \N_{0}$ and take $Q \in \Delta_{k+1,2^{j}}$. Then
\begin{align*}
    \frac{1}{2^{d}} \sum_{\delta \in \{0,1\}^{d}} \mathscr{H}^{k+1}(\Gamma_{j,\delta}(Q)) = \mathscr{H}^{k+1}(Q).
\end{align*}
\end{lemma}

\begin{proof} Recall that $Q$ is a Cartesian product of $(k+1)$ intervals and $d-(k+1)$ singletons where the intervals appear in the coordinates corresponding to $I(Q) \in \Lambda(k+1,d)$. It follows that there is a single choice of $\delta_{i}$ for $i \in I(Q)$ which ensures that $\mathscr{H}^{k+1}(\Gamma_{j,\delta}(Q)) \neq 0$, and in this case we have $\mathscr{H}^{k+1}(\Gamma_{j,\delta}(Q)) = 2^{(k+1)}\cdot \mathscr{H}^{k+1}(Q)$. In particular, we have $\mathscr{H}^{k+1}(\Gamma_{j,\delta}(Q)) = 2^{(k+1)}\cdot \mathscr{H}^{k+1}(Q)$ for $2^{d-(k+1)}$ choices of $\delta$ and $\mathscr{H}^{k+1}(\Gamma_{j,\delta}(Q)) = 0$ otherwise. We therefore have
\begin{align*}
    \frac{1}{2^{d}} \sum_{\delta \in \{0,1\}^{d}} \mathscr{H}^{k+1}(\Gamma_{j,\delta}(Q)) &= \frac{1}{2^{d}}\cdot 2^{d-(k+1)}\cdot 2^{k+1} \cdot \mathscr{H}^{k+1}(Q) = \mathscr{H}^{k+1}(Q). \qedhere
\end{align*}
\end{proof}

We end this section by recording the following homotopy estimate:

\begin{lemma}\label{lm:Homotopy} Fix $j \in \N_{0}$ and take $\delta \in \{0,1\}^{d}$. For $T \in \Srm_{k,2^{j}}(\R^{d})$, we have
\begin{align*}
    \Mbf((H_{j,\delta})_{*}([\![0,1]\!] \times T)) \leq d \cdot 2^{k} \cdot 2^{j} \cdot \Mbf(T).
\end{align*}    
\end{lemma}

\begin{proof} Take $T \in \Srm_{k,2^{j}}(\R^{d})$ and notice that
\begin{align*}
    (H_{j,\delta})_{*}([\![0,1]\!] \times T) = \sum_{i=1}^{d} (H_{j,\delta}^{i})_{*}([\![0,1]\!] \times T).
\end{align*}
For $i \in \{1,\dotsc,d\}$, we can use \cite[4.1.14]{Federer69book} to deduce that
\begin{align*}
    \Mbf((H_{j,\delta}^{i})_{*}([\![0,1]\!] \times T)) \leq 2^{k} \cdot \Vert \Gamma_{j,\delta\vert_{i}} - \Gamma_{j,\delta\vert_{i-1}} \Vert_{\infty} \cdot \Mbf(T) = 2^{k} \cdot 2^{j} \cdot \Mbf(T).
\end{align*}
The result follows.
\end{proof}

\subsection{Proof of Proposition \ref{pp:CircleToHalfIntegral}}\label{s:CircleToHalfIntegral} Fix $N \in \N$ (to be chosen later), let $\sigma \in \{0,1\}^{dN}$, and take $R \in \Srm_{k+1}(\R^{d};\R/\Z)$ with $\partial R = 0$. For $j \in \{0,\dotsc,N\}$, define $R_{j,\sigma}$ as in \eqref{Coarsenings}. Since $\partial R = 0$, we have $\partial R_{j} = 0$ for $j \in \{0,\dotsc,N-1\}$. Take $s \in [1/8,3/8]$. We shall now use these coarsenings to construct the $\tilde{Z} \in \Srm_{k+1}(\R^{d})$ of Proposition \ref{pp:CircleToHalfIntegral}; for the sake of readability, we shall omit $\sigma$ from subscripts when the dependence is clear from the context. We start by using the homotopy formula (see \cite[4.1.9]{Federer69book}) to deduce that
\begin{equation}\label{MultiscaleBdry}
\begin{aligned}
    \partial\bigg(\sum_{j=0}^{N-1} &(H_{j})_{*}([\![0,1]\!] \times \partial A_{s}(R_{j}))\bigg) \\
    &= \partial A_{s}(R_{N}) - \partial A_{s}(R_{0})+\sum_{j=0}^{N-1} ((\Gamma_{j})_{*}(\partial A_{s}(R_{j}))-\partial A_{s}(R_{j+1}))
\end{aligned}
\end{equation}
We then define
\begin{equation}
\begin{aligned}
    \tilde{Z}_{\sigma}(s) &:= A_{s}(R) + \sum_{j=0}^{N-1} (H_{j})_{*}([\![0,1]\!] \times \partial A_{s}(R_{j})) - \sum_{j=0}^{N-1}((\Gamma_{j})_{*}(A_{s}(R_{j})) - A_{s}(R_{j+1})).
\end{aligned}
\end{equation}
It follows from \eqref{MultiscaleBdry} that $\partial \tilde{Z}_{\sigma}(s) = \partial A_{s}(R_{N})$. We claim that $R-[\tilde{Z}_{\sigma}(s)]$ has coefficients in $\{0,[1/2]\}$. To see this, recall that $R-[A_{s}(R)]$ has coefficients in $\{0,[1/2]\}$, so it suffices to show that
\begin{align}\label{LiftCond1}
     2\bigg(\sum_{j=0}^{N-1} (H_{j})_{*}([\![0,1]\!] \times \partial A_{s}(R_{j})) - \sum_{j=0}^{N-1}((\Gamma_{j})_{*}(A_{s}(R_{j})) - A_{s}(R_{j+1})) \bigg) \in \ISrm_{k+1}(\R^{d}).
\end{align}
Take $j \in \{0,\dotsc,N-1\}$. Since $R_{j}-[A_{s}(R_{j})]$ has coefficients in $\{0,[1/2]\}$ and $\partial R_{j} = 0$, we must have $2 \cdot \partial A_{s}(R_{j}) \in \ISrm_{k}(\R^{d})$ and so $2\cdot(H_{j})_{*}([\![0,1]\!] \times \partial A_{s}(R_{j})) \in \ISrm_{k+1}(\R^{d})$. On the other hand, we can write 
\begin{align*}
    [(\Gamma_{j})_{*}A_{s}(R_{j})-A_{s}(R_{j+1})] &= [(\Gamma_{j})_{*}A_{s}(R_{j})]-(\Gamma_{j})_{*}R_j+ R_{j+1}-[A_{s}(R_{j+1})] \\
    &= (\Gamma_{j})_{*}([A_{s}(R_{j})]-R_{j}) + (R_{j+1}-[A_{s}(R_{j+1})]).
\end{align*}
We obtain \eqref{LiftCond1} since $R_{j}-[A_{s}(R_{j})]$ and $R_{j+1}-[A_{s}(R_{j+1})]$ have coefficients in $\{0,[1/2]\}$.

We now use \eqref{AdjustMass} and Lemma \ref{lm:Homotopy} to estimate
\begin{align*}
    \Mbf(\tilde{Z}_{\sigma}(s)) \leq 3 \cdot \Mbf(R) + C\sum_{j=0}^{N-1} 2^{j} \cdot \Mbf(\partial A_{s}(R_{j})) + \sum_{j=0}^{N-1}\Mbf((\Gamma_{j})_{*}(A_{s}(R_{j})) - A_{s}(R_{j+1})).
\end{align*}
Averaging over $s \in [1/8,3/8]$ and appealing to Lemma \ref{lm:BdryByBranching} yields
\begin{equation}\label{sAveragedLiftEst}
\begin{aligned}
    \hint_{1/8}^{3/8} \Mbf(\tilde{Z}_{\sigma}(s)) \dd s &\leq 3 \cdot \Mbf(R) + C \sum_{j=0}^{N-1} 2^{j} \cdot \Bbf(R_{j}) \\
    &+ \sum_{j=0}^{N-1} \hint_{1/8}^{3/8} \Mbf((\Gamma_{j})_{*}(A_{s}(R_{j})) - A_{s}(R_{j+1})) \dd s.
\end{aligned}
\end{equation}
We now wish to average over histories $\sigma \in \{0,1\}^{dN}$. To do so, we shall assume that 
\begin{align}\label{BranchingUnderCoarsening}
    \frac{1}{2^{dN}}\sum_{\sigma} \sum_{j=0}^{N-1} 2^{j}\cdot \Bbf(R_{j,\sigma}) &\leq C \cdot \Mbf(R)
\end{align}
and
\begin{align} \label{Commutator}
    \frac{1}{2^{dN}} \sum_{\sigma} \sum_{j=0}^{N-1} \hint_{1/8}^{3/8} \Mbf((\Gamma_{j,\sigma^{(j)}})_{*}(A_{s}(R_{j,\sigma})) - A_{s}(R_{j+1,\sigma})) \dd s&\leq C \cdot \Mbf(R).
\end{align}
We shall prove \eqref{BranchingUnderCoarsening} and \eqref{Commutator} in Sections \ref{s:BranchingUnderCoarsening} and \ref{s:Commutator} respectively. Combining \eqref{sAveragedLiftEst}, \eqref{BranchingUnderCoarsening}, and \eqref{Commutator} yields
\begin{align*}
    \frac{1}{2^{dN}} \sum_{\sigma} \hint_{1/8}^{3/8} \Mbf(\tilde{Z}_{\sigma}(s)) \dd s \leq C \cdot \Mbf(R).
\end{align*}
It follows that there is $s \in [1/8,3/8]$ (depending on $N$) with 
\begin{align*}
    \frac{1}{2^{dN}} \sum_{\sigma}\Mbf(\tilde{Z}_{\sigma}(s)) \leq C \cdot \Mbf(R).
\end{align*}
Now set $M := \#\{Q \in \Delta_{k+1}:R_{Q} \neq 0\}$. For $Q \in \Delta_{k+1}$ with $R_{Q} \neq 0$, we can work as in the proof of Lemma \ref{lm:CoarseningAverageCubes} and deduce that $[\![Q]\!]_{N,\sigma} \neq 0$ for exactly $2^{(d-k-1)N}$ choices of $\sigma \in \{0,1\}^{dN}$. It follows that $R_{N,\sigma} \neq 0$ for at most $M \cdot 2^{(d-k-1)N}$ choices of $\sigma \in \{0,1\}^{dN}$. If we choose $N \in \N$ so that
\begin{align*}
    \frac{M \cdot 2^{(d-k-1)N}}{2^{dN}} \leq \frac{1}{4},
\end{align*}
then at least $3/4$ of the choices of $\sigma \in \{0,1\}^{dN}$ satisfy $R_{N,\sigma} = 0$. On the other hand, at least $1/2$ of the choices of $\sigma \in \{0,1\}^{dN}$ satisfy $\Mbf(\tilde{Z}_{\sigma}(s)) \leq 2C \cdot \Mbf(R)$. We can therefore choose $\sigma \in \{0,1\}^{dN}$ so that $R_{N,\sigma} = 0$ and $\Mbf(\tilde{Z}_{\sigma}(s)) \leq 2C \cdot \Mbf(R)$. Finally, set $\tilde{Z} := \tilde{Z}_{\sigma}(s)$, so that $R-[\tilde{Z}]$ has coefficients in $\{0,[1/2]\}$ and
\begin{align*}
    \partial \tilde{Z} &= 0, & \Mbf(\tilde{Z}) &\leq 2C \cdot \Mbf(R).
\end{align*}
The result follows. \hfill \qedsymbol

\subsection{Coarsening and Rounding}\label{s:Commutator} We now work towards establishing \eqref{Commutator}. Recall that $R \in \Srm_{k+1}(\R^{d};\R/\Z)$ satisfies $\partial R = 0$ and that, for $\sigma \in \{0,1\}^{dN}$ and $j \in \{0,\dotsc,N\}$, we have defined $R_{j,\sigma}$ as in \eqref{Coarsenings}. As in Section \ref{s:CircleToHalfIntegral}, we shall omit $\sigma$ from subscripts when the dependence is clear from the context.

Fix $s \in [1/8,3/8]$, take $\sigma \in \{0,1\}^{dN}$, and let $j \in \{0,\dotsc,N-1\}$. For $Q' \in \Delta_{k+1,2^{j+1}}$, we can use \eqref{CoarseningCoords} to deduce that
\begin{align*}
    ((\Gamma_{j})_{*}A_{s}(R_{j})-A_{s}(R_{j+1}))_{Q'} = \sum_{Q:\Gamma_{j}(Q)=Q'} A_{s}((R_{j})_{Q})-A_{s}\bigg(\sum_{Q:\Gamma_{j}(Q)=Q'}(R_{j})_{Q}\bigg).
\end{align*}
It follows from Lemma \ref{lm:AverageRoundings} that
\begin{align*}
    \hint_{1/8}^{3/8} \vert ((\Gamma_{j})_{*}A_{s}(R_{j}) &- A_{s}(R_{j+1}))_{Q'} \vert \dd s \\
    &\leq 8\bigg(\sum_{Q:\Gamma_{j}(Q)=Q'} V(\vert (R_{j})_{Q}\vert)-V(\vert(R_{j+1})_{Q'}\vert) \bigg)
\end{align*}
and so
\begin{equation}\label{CommutatorEst1}
\begin{aligned}
    \hint_{1/8}^{3/8} \Mbf((\Gamma_{j})_{*}&A_{s}(R_{j}) - A_{s}(R_{j+1})) \dd s \\
    &\leq 8\sum_{Q'}\mathscr{H}^{k+1}(Q')\bigg(\sum_{Q:\Gamma_{j}(Q)=Q'} V(\vert (R_{j})_{Q}\vert)-V(\vert(R_{j+1})_{Q'}\vert) \bigg) \\
    &= 8\bigg(\sum_{Q}\mathscr{H}^{k+1}(\Gamma_{j}(Q))\cdot V(\vert (R_{j})_{Q}\vert) - \Mbf_{V}(R_{j+1})\bigg).
\end{aligned}
\end{equation}
To obtain \eqref{Commutator}, we first use \eqref{CommutatorEst1} to deduce that
\begin{equation}\label{CommutatorEst2}
\begin{aligned}
     &\frac{1}{2^{dN}}\sum_{\sigma \in \{0,1\}^{dN}}\sum_{j=0}^{N-1}\hint_{1/8}^{3/8} \Mbf((\Gamma_{j,\sigma^{(j)}})_{*}A_{s}(R_{j,\sigma}) - A_{s}(R_{j+1,\sigma})) \dd s  \\
     &\leq \frac{8}{2^{dN}}\sum_{j=0}^{N-1}\sum_{\sigma \in \{0,1\}^{dN}}\bigg(\sum_{Q}\mathscr{H}^{k+1}(\Gamma_{j,\sigma^{(j)}}(Q))\cdot V(\vert (R_{j,\sigma})_{Q}\vert) - \Mbf_{V}(R_{j+1,\sigma})\bigg).
\end{aligned}
\end{equation}
Take $\sigma \in \{0,1\}^{dN}$. Notice that the term in parantheses in \eqref{CommutatorEst2} depends only on $(\sigma^{(0)},\dotsc,\sigma^{(j)})$ and that there are $2^{d(N-1-j)}$ choices of $\tau \in \{0,1\}^{dN}$ with $\tau^{(i)} = \sigma^{(i)}$ for $i \in \{0,\dotsc,j\}$. We can therefore rewrite \eqref{CommutatorEst2} as follows:
\begin{align}\label{CommutatorEst3}
     \frac{1}{2^{dN}}\sum_{\sigma \in \{0,1\}^{dN}}\sum_{j=0}^{N-1}\hint_{1/8}^{3/8} \Mbf((\Gamma_{j,\sigma^{(j)}})_{*}A_{s}(R_{j,\sigma}) - A_{s}(R_{j+1,\sigma})) \dd s \leq 8\sum_{j=0}^{N-1} E_{j}
\end{align}
where, for $j \in \{0,\dotsc,N-1\}$, 
\begin{align*}
     E_{j}:=\frac{1}{2^{d(j+1)}}\sum_{\tau \in \{0,1\}^{d(j+1)}}\bigg(\sum_{Q}\mathscr{H}^{k+1}(\Gamma_{j,\tau^{(j)}}(Q))\cdot V(\vert (R_{j,\tau})_{Q}\vert) - \Mbf_{V}(R_{j+1,\tau})\bigg).
\end{align*}
Take $j \in \{0,\dotsc,N-1\}$. We now use Lemma \ref{lm:CoarseningAverageCubes} to deduce that
\begin{align*}
   E_{j} &= \frac{1}{2^{dj}}\sum_{\tau \in \{0,1\}^{dj}}\frac{1}{2^{d}}\sum_{\delta \in \{0,1\}^{d}}\bigg(\sum_{Q}\mathscr{H}^{k+1}(\Gamma_{j,\delta}(Q))\cdot V(\vert (R_{j,\tau})_{Q}\vert) - \Mbf_{V}((\Gamma_{j,\delta})_{*}R_{j,\tau})\bigg) \\
    &=\frac{1}{2^{dj}}\sum_{\tau \in \{0,1\}^{dj}}\bigg(\Mbf_{V}(R_{j,\tau})-\frac{1}{2^{d}}\sum_{\delta \in \{0,1\}^{d}} \Mbf_{V}((\Gamma_{j,\delta})_{*}R_{j,\tau})\bigg) \\
    &= \frac{1}{2^{dj}}\sum_{\tau \in \{0,1\}^{dj}}\Mbf_{V}(R_{j,\tau}) - \frac{1}{2^{d(j+1)}}\sum_{\tau \in \{0,1\}^{d(j+1)}}\Mbf_{V}(R_{j+1,\tau})
\end{align*}
Here, at $j=0$, we identify $\{0,1\}^{0} \cong \{\varnothing\}$ and set $R_{0,\varnothing}=R$. It follows that
\begin{align*}
    &\frac{1}{2^{dN}}\sum_{\sigma \in \{0,1\}^{dN}}\sum_{j=0}^{N-1}\hint_{1/8}^{3/8} \Mbf((\Gamma_{j,\sigma^{(j)}})_{*}A_{s}(R_{j,\sigma}) - A_{s}(R_{j+1,\sigma})) \dd s \\
    &\leq 8\bigg(\Mbf_{V}(R)-\frac{1}{2^{dN}}\sum_{\sigma \in \{0,1\}^{dN}} \Mbf_{V}(R_{N,\sigma})\bigg) \leq 8 \cdot \Mbf_{V}(R).
\end{align*}
We obtain \eqref{Commutator} after noting that $V(t) \leq \vert t \vert$ for $t \in \R$. 

\subsection{Branching under Coarsening}\label{s:BranchingUnderCoarsening} In this section, we shall establish \eqref{BranchingUnderCoarsening}. We start by proving the following one-step estimate:

\begin{proposition}\label{pp:OneStepBranchingUnderCoarsening} Fix $j \in \N_{0}$. For $R \in \Srm_{k+1,2^{j}}(\R^{d};\R/\Z)$ with $\partial R = 0$, we have
\begin{equation}\label{cc:OneStepBranchingUnderCoarsening}
\begin{aligned}
    2^{j}\cdot\Bbf(R) &\leq \frac{1}{2^{d}}\sum_{\delta \in \{0,1\}^{d}}2^{j}\cdot\Bbf((\Gamma_{j,\delta})_{*}R) \\
    &+ (k+1)\bigg(\Mbf_{V}(R)-\frac{1}{2^{d}}\sum_{\delta \in \{0,1\}^{d}}\Mbf_{V}((\Gamma_{j,\delta})_{*}R)\bigg).
\end{aligned}
\end{equation}
\end{proposition}

\begin{proof} To prove Proposition \ref{pp:OneStepBranchingUnderCoarsening}, we shall coarsen in one direction at a time. For $i \in \{1,\dotsc,d\}$, we set 
\begin{align*}
    \Phi^{(i)}_{j,\delta} := \mathrm{id}_{\R^{i-1}} \times \Gamma_{j,\delta} \times \mathrm{id}_{\R^{d-i}} \hspace{1em} \text{for $\delta \in \{0,1\}$}.
\end{align*}

\begin{claim} Fix $i \in \{1,\dotsc,d\}$ and take $R \in \Srm_{k+1,2^{j}}(\R^{d};\R/\Z)$ with $\partial R = 0$. For $\eta \in \{0,1\}^{i-1}$, we have
\begin{equation}\label{OneDirectionBranchingUnderCoarsening}
\begin{aligned}
    2^{j}\cdot\Bbf((\Gamma_{j,\eta})_{*}R) &\leq \frac{1}{2}\sum_{\delta \in \{0,1\}}2^{j}\cdot\Bbf((\Phi^{(i)}_{j,\delta})_{*}(\Gamma_{j,\eta})_{*}R) \\
    &+ (k+1)\bigg(\Mbf_{V}((\Gamma_{j,\eta})_{*}R)-\frac{1}{2}\sum_{\delta \in \{0,1\}}\Mbf_{V}((\Phi^{(i)}_{j,\delta})_{*}(\Gamma_{j,\eta})_{*}R)\bigg).
\end{aligned}
\end{equation}
\end{claim}

\begin{subproof}[\emph{Proof}] Take $\eta \in \{0,1\}^{i-1}$. For the duration of the proof, we make the following abbreviations:
\begin{align*}
    R &:= (\Gamma_{j,\eta})_{*}R, & \Phi_{j,\delta} &:= \Phi^{(i)}_{j,\delta} \hspace{1em} \text{for $\delta \in \{0,1\}$}.
\end{align*}
Take $\delta \in \{0,1\}$. We shall use $Q,Q'$ and $F,F'$ to denote the $(k+1)$-cubes and $k$-faces before and after applying $\Phi_{j,\delta}$; as in Section \ref{s:Coarsenings}, we shall describe $F,Q$ as \emph{fine} and $F',Q'$ as \emph{coarse}. Notice that these cubes and faces lie on partially coarsened rectangular grids and so they need not belong to $\Delta_{k+1,2^{j}}$ and $\Delta_{k,2^{j}}$. 

Fix a coarse $F'$. First suppose that $F'$ contains an interval in the $e_{i}$ direction. Then there is a unique fine $F$ with $\Phi_{j,\delta}(F)=F'$. Furthermore, if $F' \prec Q'$, then there is a unique fine $Q$ with $\Phi_{j,\delta}(Q)=Q'$ and so $\Phi_{j,\delta}$ induces a bijection
\begin{align*}
    \{Q: F \prec Q\} \to \{Q': F' \prec Q'\}.
\end{align*}
It then follows from \eqref{CoarseningCoords} that $((\Phi_{j,\delta})_{*}R)_{Q'}=R_{Q}$ and so
\begin{align}\label{Parallel}
    \Bbf_{F'}((\Phi_{j,\delta})_{*}R) = \Bbf_{F}(R).
\end{align}

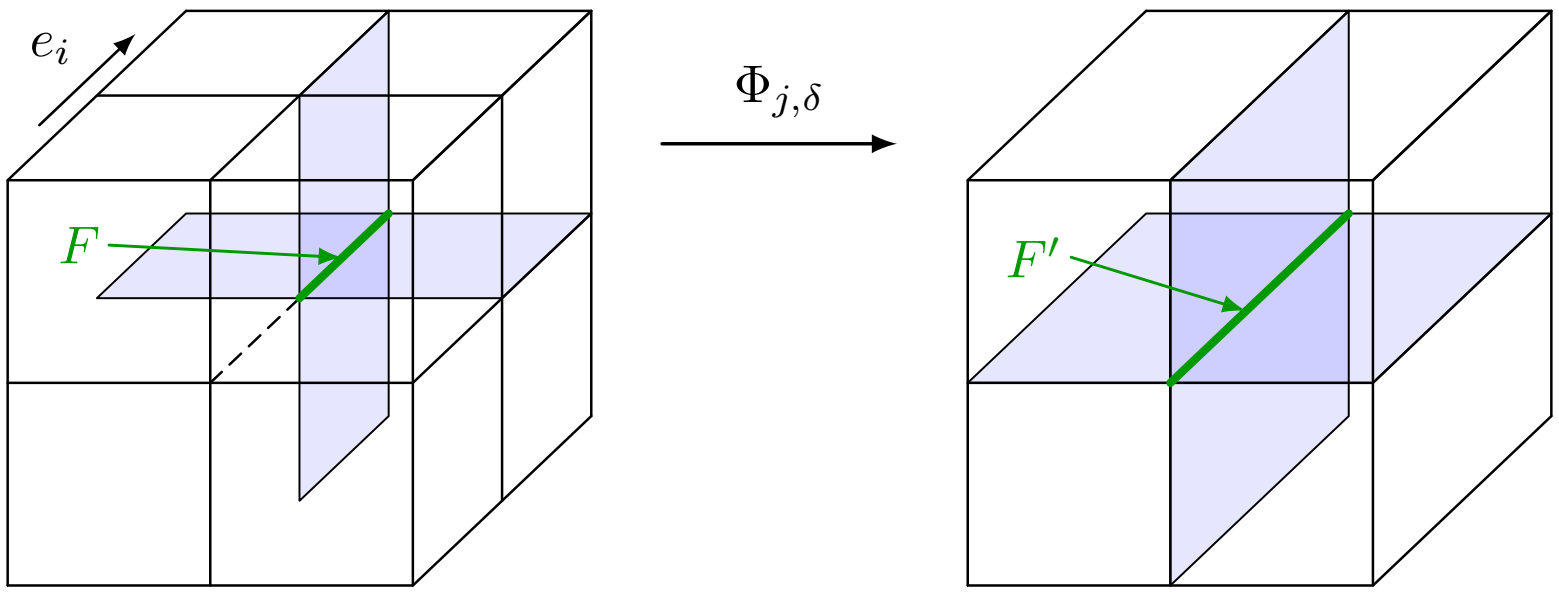
\begin{figure}[h!]
    \centering
    \begingroup
    \begin{tikzpicture}[
        x={(13.4mm,0mm)}, y={(5.9mm,5.6mm)}, z={(0mm,13.4mm)},
        font=\small, line join=round, line cap=round,
        grid edge/.style={draw=black,line width=.47pt},
        incident/.style={draw=black,fill=blue,fill opacity=0.1,line width=.37pt},
        face/.style={draw=green!60!black,line width=1.55pt},
        pointer/.style={draw=green!60!black,line width=.55pt,-latex},
        tag/.style={text=green!60!black,inner sep=1.4pt}
    ]

    \def\drawbox{%
        \foreach \a in {0,1,2}{
            \draw[grid edge] (\a,0,0) -- (\a,0,2) -- (\a,2,2);
            \draw[grid edge] (0,0,\a) -- (2,0,\a) -- (2,2,\a);
        }
        \draw[grid edge] (0,2,2) -- (2,2,2) -- (2,2,0);
    }
    \def\finegrid{%
        \drawbox
        \draw[grid edge] (0,1,2) -- (2,1,2) -- (2,1,0);
    }
 
    \draw[black,->,>=latex,line width=.5pt]
        (-.13,.65,2) -- (-.13,1.73,2)
        node[midway,above left=-1pt] {$e_{i}$};
    \draw[->,>=latex,line width=.65pt]
        (3.23,0,2.18) -- (4.39,0,2.18)
        node[midway,above=1pt] {$\Phi_{j,\delta}$};
    
    \def\sheets#1{%
        \path[incident] (0,#1,1) -- (2,#1,1) -- (2,2,1) -- (0,2,1) -- cycle;
        \path[incident] (1,#1,0) -- (1,2,0) -- (1,2,2) -- (1,#1,2) -- cycle;
    }
    \sheets{1}
    \finegrid
    \draw[grid edge,densely dashed] (1,0,1) -- (1,1,1);
    \draw[face] (1,1,1) -- (1,2,1);
    \draw[pointer] (.50,0,1.68) node[tag,left] {$F$}
        -- (1,1.48,1);
    \begin{scope}[xshift=63.5mm]
        \sheets{0}
        \drawbox
        \draw[face] (1,0,1) -- (1,2,1);
        \draw[pointer] (.51,0,1.62) node[tag,left] {$F'$}
            -- (1,.85,1);
    \end{scope}
    \end{tikzpicture}
    \endgroup
    \caption{The case $F' \parallel e_{i}$.}
\end{figure}

Now suppose that $F'$ is perpendicular to the $e_{i}$ direction. In this case, there are two fine faces $F_{1}$, $F_{2}$ which map to $F'$ under $\Phi_{j,\delta}$ and we have
\begin{align}\label{PerpFaceSize}
    \mathscr{H}^{k}(F_{1}) = \mathscr{H}^{k}(F') = \mathscr{H}^{k}(F_{2}).
\end{align}
In analogy with \eqref{Parallel}, we wish to relate $\Bbf_{F'}((\Phi_{j,\delta})_{*}R)$ and $\Bbf_{F_{1}}(R)+\Bbf_{F_{2}}(R)$. In fact, we shall show that the defect between these two quantities can be controlled via terms of the form $V(\vert R_{Q}\vert)$ and $V(\vert((\Phi_{j,\delta})_{*}R)_{Q'}\vert)$.

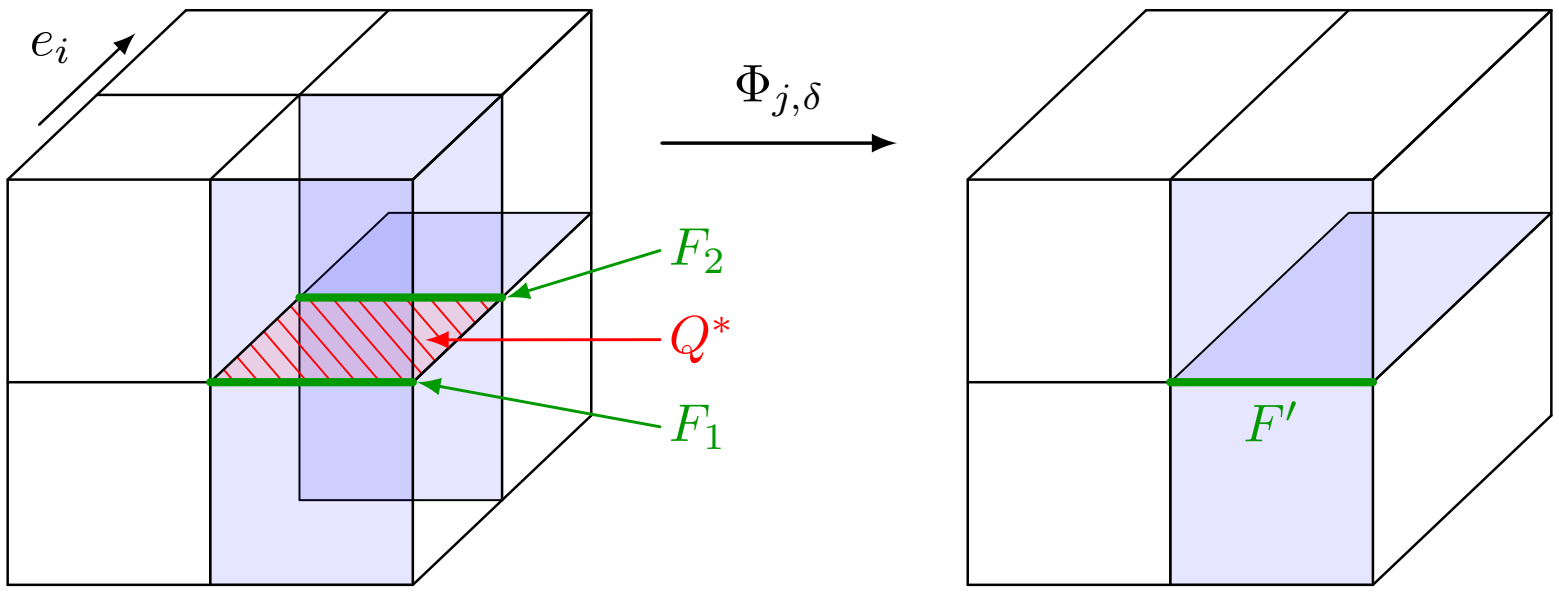
\begin{figure}[h!]
    \centering
    \begingroup
    \begin{tikzpicture}[
        x={(13.4mm,0mm)}, y={(5.9mm,5.6mm)}, z={(0mm,13.4mm)},
        font=\small, line join=round, line cap=round,
        grid edge/.style={draw=black,line width=.47pt},
        incident/.style={draw=black,fill=blue,fill opacity=0.1,line width=.37pt},
        face/.style={draw=green!60!black,line width=1.55pt},
        pointer/.style={draw=green!60!black,line width=.55pt,-latex},
        tag/.style={text=green!60!black,inner sep=1.4pt}
    ]

    \def\drawbox{%
        \foreach \a in {0,1,2}{
            \draw[grid edge] (\a,0,0) -- (\a,0,2) -- (\a,2,2);
            \draw[grid edge] (0,0,\a) -- (2,0,\a) -- (2,2,\a);
        }
        \draw[grid edge] (0,2,2) -- (2,2,2) -- (2,2,0);
    }
    \def\finegrid{%
        \drawbox
        \draw[grid edge] (0,1,2) -- (2,1,2) -- (2,1,0);
    }

    \draw[black,->,>=latex,line width=.5pt]
        (-.13,.65,2) -- (-.13,1.73,2)
        node[midway,above left=-1pt] {$e_{i}$};
    \draw[->,>=latex,line width=.65pt]
        (3.23,0,2.18) -- (4.39,0,2.18)
        node[midway,above=1pt] {$\Phi_{j,\delta}$};
    
    \def\verticalsheet#1{%
        \path[incident] (1,#1,0) -- (2,#1,0) -- (2,#1,2) -- (1,#1,2) -- cycle;
    }
    \def\recedingsheet#1{%
        \path[incident] (1,#1,1) -- (2,#1,1) -- (2,2,1) -- (1,2,1) -- cycle;
    }
    \verticalsheet{1}
    \recedingsheet{1}
    \verticalsheet{0}
    \begin{scope}
        \clip (1,0,1) -- (2,0,1) -- (2,1,1) -- (1,1,1) -- cycle;
        \fill[red,fill opacity=0.1] (1,0,1) -- (2,0,1) -- (2,1,1) -- (1,1,1) -- cycle;
        \foreach \u in {0,.12,...,1.8}{
            \draw[red,line width=.35pt] ({1+\u},0,1) -- ({.2+\u},1,1);
        }
    \end{scope}
    \draw[grid edge] (1,0,1) -- (1,1,1) (2,0,1) -- (2,1,1);
    \finegrid
    \draw[face] (1,0,1) -- (2,0,1) (1,1,1) -- (2,1,1);
    \draw[pointer] (3.22,0,1.65) node[tag,right] {$F_2$} -- (2.02,1,1);
    \draw[pointer,draw=red] (3.22,0,1.21) node[tag,right,text=red] {$Q^{*}$}
        -- (1.84,.5,1);
    \draw[pointer] (3.22,0,.78) node[tag,right] {$F_1$} -- (2.02,0,1);
    \begin{scope}[xshift=63.5mm]
        \verticalsheet{0}
        \recedingsheet{0}
        \drawbox
        \draw[face] (1,0,1) -- (2,0,1);
        \node[tag,below=2pt] at (1.5,0,1) {$F'$};
    \end{scope}
    \end{tikzpicture}
    \endgroup
    \caption{The case $F' \perp e_{i}$.}
\end{figure}

To start, notice that there is a unique $Q^{*}$ with $F_{1} \prec Q^{*}$ and $F_{2} \prec Q^{*}$; for this cube we have $\Phi_{j,\delta}(Q^{*}) = F'$ and so $\mathscr{H}^{k+1}(\Phi_{j,\delta}(Q^{*})) = 0$. In fact, we have
\begin{align}\label{PerpIncidence}
    \{Q: F' \prec \Phi_{j,\delta}(Q)\} = (\{Q: F_{1} \prec Q\}\backslash\{Q^{*}\}) \cup (\{Q: F_{2} \prec Q\}\backslash \{Q^{*}\}).
\end{align}
Since the two sets in the union above are disjoint, we have
\begin{align}\label{PerpIncidence1}
    \frac{1}{2}\sum_{Q: F' \prec \Phi_{j,\delta}(Q)} V(\vert R_{Q} \vert) = \frac{1}{2}\sum_{Q: F_{1} \prec Q} V(\vert R_{Q} \vert) + \frac{1}{2}\sum_{Q:F_{2} \prec Q} V(\vert R_{Q} \vert) - V(\vert R_{Q^{*}}\vert)
\end{align}
and
\begin{align}\label{PerpIncidence2}
    \frac{1}{2}\sum_{Q: F' \prec \Phi_{j,\delta}(Q)} \vert R_{Q} \vert = \frac{1}{2}\sum_{Q: F_{1} \prec Q} \vert R_{Q} \vert + \frac{1}{2}\sum_{Q:F_{2} \prec Q} \vert R_{Q} \vert - \vert R_{Q^{*}}\vert.
\end{align}
Furthermore, since $(\partial R)_{F_{1}} = (\partial R)_{F_{2}} = 0$, we can work as in Lemma \ref{lm:BranchingToNonBranching} to deduce that
\begin{align}\label{PerpIncidence2.5}
    \vert R_{Q_{*}} \vert &\leq \frac{1}{2} \sum_{Q: F_{1} \prec Q} \vert R_{Q} \vert, & \vert R_{Q_{*}} \vert &\leq \frac{1}{2} \sum_{Q: F_{2} \prec Q} \vert R_{Q} \vert.
\end{align}
Since $t \mapsto V(t+\vert R_{Q^{*}} \vert) - V(\vert R_{Q^{*}}\vert)$ is subadditive on $[0,\infty)$, we can use \eqref{PerpIncidence2} together with \eqref{PerpIncidence2.5} to deduce that
\begin{equation}\label{PerpIncidence3}
\begin{aligned}
    V\bigg(\frac{1}{2}\sum_{Q: F' \prec \Phi_{j,\delta}(Q)} &\vert R_{Q} \vert\bigg) + V(\vert R_{Q^{*}} \vert) \\
    &\leq V\bigg(\frac{1}{2}\sum_{Q:F_{1} \prec Q} \vert R_{Q}\vert\bigg) + V\bigg(\frac{1}{2}\sum_{Q:F_{2} \prec Q} \vert R_{Q}\vert\bigg).
\end{aligned}
\end{equation}
Subtracting \eqref{PerpIncidence3} from \eqref{PerpIncidence1} yields
\begin{align}\label{Perp1}
    \frac{1}{2}\sum_{Q: F' \prec \Phi_{j,\delta}(Q)} V(\vert R_{Q} \vert) - V\bigg(\frac{1}{2}\sum_{Q: F' \prec \Phi_{j,\delta}(Q)} &\vert R_{Q} \vert\bigg) \geq \Bbf_{F_{1}}(R)+\Bbf_{F_{2}}(R).
\end{align}
We now compare the left-hand side of \eqref{Perp1} to $\Bbf_{F'}((\Phi_{j,\delta})_{*}R)$. Recall that 
\begin{align*}
    \Bbf_{F'}((\Phi_{j,\delta})_{*}R) &= \frac{1}{2}\sum_{Q':F' \prec Q'} V(\vert((\Phi_{j,\delta})_{*}R)_{Q'}\vert) - V\bigg(\frac{1}{2}\sum_{Q':F' \prec Q'} \vert((\Phi_{j,\delta})_{*}R)_{Q'}\vert\bigg).
\end{align*}
We can use \eqref{CoarseningCoords} to deduce that
\begin{align*}
    \frac{1}{2}\sum_{Q':F' \prec Q'} \vert ((\Phi_{j,\delta})_{*}R)_{Q'} \vert \leq \frac{1}{2}\sum_{Q':F' \prec Q'} \sum_{Q:\Phi_{j,\delta}(Q)=Q'}\vert R_{Q}\vert = \frac{1}{2}\sum_{Q:F' \prec \Phi_{j,\delta}(Q)} \vert R_{Q} \vert
\end{align*}
and so
\begin{align}\label{Perp2}
    \Bbf_{F'}((\Phi_{j,\delta})_{*}R) \geq \frac{1}{2}\sum_{Q':F' \prec Q'} V(\vert((\Phi_{j,\delta})_{*}R)_{Q'}\vert)-V\bigg(\frac{1}{2}\sum_{Q:F' \prec \Phi_{j,\delta}(Q)} \vert R_{Q} \vert\bigg)
\end{align}
Combining \eqref{Perp1} and \eqref{Perp2} yields 
\begin{equation}\label{Perp3}
\begin{aligned}
    \frac{1}{2}\sum_{Q: F' \prec \Phi_{j,\delta}(Q)} V(\vert R_{Q} \vert) + \Bbf_{F'}((\Phi_{j,\delta})_{*}R) &\geq \Bbf_{F_{1}}(R)+\Bbf_{F_{2}}(R) \\
    &+ \frac{1}{2}\sum_{Q':F' \prec Q'} V(\vert((\Phi_{j,\delta})_{*}R)_{Q'}\vert).
\end{aligned}
\end{equation}
For a coarse $Q'$, we define
\begin{align*}
    \alpha_{Q'} := \sum_{Q: \Phi_{j,\delta}(Q)=Q'} V(\vert R_{Q} \vert) - V\bigg(\bigg\vert \sum_{Q:\Phi_{j,\delta}(Q)=Q'} R_{Q}\bigg\vert\bigg)
\end{align*}
so that, via \eqref{CoarseningCoords} and \eqref{Perp3}, we obtain
\begin{align}\label{Perp}
    \Bbf_{F'}((\Phi_{j,\delta})_{*}R) &\geq \Bbf_{F_{1}}(R) + \Bbf_{F_{2}}(R) - \frac{1}{2}\sum_{Q':F' \prec Q'} \alpha_{Q'}.
\end{align}
We remark that the subadditivity of $V$ ensures that $\alpha_{Q'} \geq 0$ for all coarse $Q'$. We shall now use \eqref{Parallel} and \eqref{Perp} to obtain global estimates. Summing \eqref{Perp} over coarse $F'$ with $F' \perp e_{i}$ and appealing to \eqref{PerpFaceSize} yields
\begin{equation}\label{PerpSum}
\begin{aligned}
    \sum_{F' \perp e_{i}} \mathscr{H}^{k}(F')\cdot \Bbf_{F'}((\Phi_{j,\delta})_{*}R) &\geq \sum_{F \perp e_{i}} \mathscr{H}^{k}(F) \cdot \Bbf_{F}(R) \\
    &- \frac{1}{2}\sum_{F' \perp e_{i}}\mathscr{H}^{k}(F')\sum_{Q': F' \prec Q'} \alpha_{Q'}.
\end{aligned}
\end{equation}
Here, we have used the fact that, for every fine $F$ with $F \perp e_{i}$, there is a unique coarse $F'$ and a unique $m \in \{1,2\}$ with $F = F_{m}$. Notice that each coarse $Q'$ has exactly $2(k+1)$ faces $F'$ with
\begin{align*}
    2^{j} \cdot \mathscr{H}^{k}(F') &\leq \mathscr{H}^{k+1}(Q').
\end{align*}
We can therefore estimate the last term of \eqref{PerpSum} as follows:
\begin{align}\label{Perp4}
    \frac{1}{2}\sum_{F' \perp e_{i}}\mathscr{H}^{k}(F')\sum_{Q': F' \prec Q'} \alpha_{Q'} \leq \frac{k+1}{2^{j}}\sum_{Q'}\mathscr{H}^{k+1}(Q')\cdot \alpha_{Q'}.
\end{align}
We then use \eqref{CoarseningCoords} to deduce that
\begin{align*}
    \sum_{Q'}\mathscr{H}^{k+1}(Q')\cdot \alpha_{Q'} &= \sum_{Q'}\mathscr{H}^{k+1}(Q')\sum_{Q: \Phi_{j,\delta}(Q)=Q'} V(\vert R_{Q}\vert) - \Mbf_{V}((\Phi_{j,\delta})_{*}R) \\
    &= \sum_{Q} \mathscr{H}^{k+1}(\Phi_{j,\delta}(Q))\cdot V(\vert R_{Q}\vert) - \Mbf_{V}((\Phi_{j,\delta})_{*}R).
\end{align*}
and so, after averaging over $\delta \in \{0,1\}$, we obtain
\begin{align}\label{Perp5}
    \frac{1}{2}\sum_{\delta \in \{0,1\}}\sum_{Q'}\mathscr{H}^{k+1}(Q')\cdot \alpha_{Q'} = \Mbf_{V}(R)-\frac{1}{2}\sum_{\delta \in \{0,1\}}\Mbf_{V}((\Phi_{j,\delta})_{*}R).
\end{align}
Combining \eqref{Perp4} and \eqref{Perp5} with the average of  \eqref{PerpSum} over $\delta \in \{0,1\}$ yields
\begin{equation}\label{PerpAverageSum}
\begin{aligned}
    \frac{1}{2}\sum_{\delta \in \{0,1\}}\sum_{F' \perp e_{i}} \mathscr{H}^{k}(F') &\cdot \Bbf_{F'}((\Phi_{j,\delta})_{*}R) \geq \sum_{F \perp e_{i}} \mathscr{H}^{k}(F) \cdot \Bbf_{F}(R) \\
    &- \frac{k+1}{2^{j}}\bigg(\Mbf_{V}(R)-\frac{1}{2}\sum_{\delta \in \{0,1\}}\Mbf_{V}((\Phi_{j,\delta})_{*}R)\bigg).
\end{aligned}
\end{equation}
Take $\delta \in \{0,1\}$ as above. Summing \eqref{Parallel} over coarse $F'$ with $F' \parallel e_{i}$ yields
\begin{align}\label{ParallelSum}
    \sum_{F' \parallel e_{i}} \mathscr{H}^{k}(F')\cdot \Bbf_{F'}((\Phi_{j,\delta})_{*}R) = \sum_{F \parallel e_{i}} \mathscr{H}^{k}(\Phi_{j,\delta}(F))\cdot \Bbf_{F}(R).
\end{align}
Averaging \eqref{ParallelSum} over $\delta \in \{0,1\}$ yields
\begin{align}\label{ParallelAverageSum}
    \frac{1}{2}\sum_{\delta \in \{0,1\}}\sum_{F' \parallel e_{i}} \mathscr{H}^{k}(F') \cdot \Bbf_{F'}((\Phi_{j,\delta})_{*}R) = \sum_{F \parallel e_{i}} \mathscr{H}^{k}(F)\cdot \Bbf_{F}(R).
\end{align}
Combining \eqref{PerpAverageSum} and \eqref{ParallelAverageSum} yields
\begin{align*}
    2^{j}\cdot\Bbf(R) &\leq \frac{1}{2}\sum_{\delta \in \{0,1\}}2^{j}\cdot\Bbf((\Phi_{j,\delta})_{*}R) \\
    &+ (k+1)\bigg(\Mbf_{V}(R)-\frac{1}{2}\sum_{\delta \in \{0,1\}}\Mbf_{V}((\Phi_{j,\delta})_{*}R)\bigg).    
\end{align*}
The result follows. \hfill \qedsymbol
\end{subproof}

\vspace{0.5em}

Now take $R \in \Srm_{k+1,2^{j}}(\R^{d};\R/\Z)$ with $\partial R = 0$. To conclude, we shall establish the following estimate for $i \in \{1,\dotsc,d\}$:
\begin{equation}\label{ithDirectionBranchingUnderCoarsening}
\begin{aligned}
    2^{j}\cdot\Bbf(R) &\leq \frac{1}{2^{i}}\sum_{\eta \in \{0,1\}^{i}}2^{j}\cdot\Bbf((\Gamma_{j,\eta})_{*}R) \\
    &+ (k+1)\bigg(\Mbf_{V}(R)-\frac{1}{2^{i}}\sum_{\eta \in \{0,1\}^{i}}\Mbf_{V}((\Gamma_{j,\eta})_{*}R)\bigg).
\end{aligned}
\end{equation}
Notice that \eqref{ithDirectionBranchingUnderCoarsening} agrees with the conclusion \eqref{OneDirectionBranchingUnderCoarsening} of the claim above in the case $i=1$. Now take $i \in \{1,\dotsc,d-1\}$ and suppose that \eqref{ithDirectionBranchingUnderCoarsening} holds. Appealing to the claim at every $\eta \in \{0,1\}^{i}$ yields
\begin{align*}
    2^{j}\cdot\Bbf(R) &\leq \frac{1}{2^{i+1}}\sum_{\eta \in \{0,1\}^{i}}\sum_{\delta \in \{0,1\}}2^{j}\cdot\Bbf((\Phi^{(i+1)}_{j,\delta})_{*}(\Gamma_{j,\eta})_{*}R) \\
    &+ (k+1)\bigg(\Mbf_{V}(R)-\frac{1}{2^{i+1}}\sum_{\eta \in \{0,1\}^{i}}\sum_{\delta \in \{0,1\}}\Mbf_{V}((\Phi^{(i+1)}_{j,\delta})_{*}(\Gamma_{j,\eta})_{*}R)\bigg)
\end{align*}
Since $\Phi^{(i+1)}_{j,\delta} \circ \Gamma_{j,\eta} = \Gamma_{j,(\eta,\delta)}$ for $\eta \in \{0,1\}^{i}$ and $\delta \in \{0,1\}$, we obtain 
\begin{align*}
    2^{j}\cdot\Bbf(R) &\leq \frac{1}{2^{i+1}}\sum_{\eta \in \{0,1\}^{i+1}}2^{j}\cdot\Bbf((\Gamma_{j,\eta})_{*}R) \\
    &+ (k+1)\bigg(\Mbf_{V}(R)-\frac{1}{2^{i+1}}\sum_{\eta \in \{0,1\}^{i+1}}\Mbf_{V}((\Gamma_{j,\eta})_{*}R)\bigg).
\end{align*}
The result follows.
\end{proof}

We shall now use Proposition \ref{pp:OneStepBranchingUnderCoarsening} to establish \eqref{BranchingUnderCoarsening}. Take $R \in \Srm_{k+1}(\R^{d};\R/\Z)$ with $\partial R = 0$. For $\sigma \in \{0,1\}^{dN}$ and $j \in \{0,\dotsc,N\}$, we define $R_{j,\sigma}$ as in \eqref{Coarsenings}. For $\sigma \in \{0,1\}^{dN}$, notice that $\Bbf(R_{j,\sigma})$ depends only on $(\sigma^{(0)},\dotsc,\sigma^{(j-1)})$ and that there are $2^{d(N-j)}$ choices of $\tau \in \{0,1\}^{dN}$ with $\tau^{(i)} = \sigma^{(i)}$ for $i \in \{0,\dotsc,j-1\}$. It follows that
\begin{align}\label{BranchingUnderCoarsening1}
    \frac{1}{2^{dN}}\sum_{\sigma \in \{0,1\}^{dN}} \sum_{j=0}^{N-1} 2^{j}\cdot\Bbf(R_{j,\sigma}) = \sum_{j=0}^{N-1}\frac{1}{2^{dj}} \sum_{\tau \in \{0,1\}^{dj}} 2^{j}\cdot \Bbf(R_{j,\tau}).
\end{align}
Take $j \in \{0,\dotsc,N-1\}$. In what follows, we interpret $\{0,1\}^{0}\cong\{\varnothing\}$ and set $R_{0,\varnothing}=R$ as in Section \ref{s:Commutator}. Averaging \eqref{cc:OneStepBranchingUnderCoarsening} with $R = R_{j,\tau}$ for $\tau \in \{0,1\}^{dj}$ yields
\begin{align*}
    \frac{1}{2^{dj}}&\sum_{\tau \in \{0,1\}^{dj}} 2^{j}\cdot\Bbf(R_{j,\tau}) \leq \frac{1}{2^{d(j+1)}}\sum_{\tau \in \{0,1\}^{dj}}\sum_{\delta \in \{0,1\}^{d}}2^{j}\cdot\Bbf((\Gamma_{j,\delta})_{*}R_{j,\tau}) \\
    &+ (k+1)\bigg(\frac{1}{2^{dj}}\sum_{\tau \in \{0,1\}^{dj}}\Mbf_{V}(R_{j,\tau})-\frac{1}{2^{d(j+1)}}\sum_{\tau \in \{0,1\}^{dj}}\sum_{\delta \in \{0,1\}^{d}}\Mbf_{V}((\Gamma_{j,\delta})_{*}R_{j,\tau})\bigg).
\end{align*}
In particular, we have
\begin{equation}\label{BranchingUnderCoarsening2}
\begin{aligned}
    \frac{1}{2^{dj}}&\sum_{\tau \in \{0,1\}^{dj}} 2^{j}\cdot\Bbf(R_{j,\tau}) \leq \frac{1}{2^{d(j+1)}}\sum_{\tau \in \{0,1\}^{d(j+1)}}2^{j}\cdot\Bbf(R_{j+1,\tau}) \\
    &+ (k+1)\bigg(\frac{1}{2^{dj}}\sum_{\tau \in \{0,1\}^{dj}}\Mbf_{V}(R_{j,\tau})-\frac{1}{2^{d(j+1)}}\sum_{\tau \in \{0,1\}^{d(j+1)}}\Mbf_{V}(R_{j+1,\tau})\bigg).
\end{aligned}
\end{equation}
Summing \eqref{BranchingUnderCoarsening2} over $j \in \{0,\dotsc,N-1\}$ yields
\begin{equation}\label{BranchingUnderCoarsening3}
\begin{aligned}
    \sum_{j=0}^{N-1}\frac{1}{2^{dj}}\sum_{\tau \in \{0,1\}^{dj}} 2^{j}&\cdot\Bbf(R_{j,\tau}) \leq \frac{1}{2}\sum_{j=1}^{N}\frac{1}{2^{dj}}\sum_{\tau \in \{0,1\}^{dj}}2^{j}\cdot\Bbf(R_{j,\tau}) \\
    &+ (k+1)\bigg(\Mbf_{V}(R)-\frac{1}{2^{dN}}\sum_{\tau \in \{0,1\}^{dN}}\Mbf_{V}(R_{N,\tau})\bigg).
\end{aligned}
\end{equation}
Moving the first $(N-1)$ terms of the branching term on the right hand of \eqref{BranchingUnderCoarsening3} to the left yields
\begin{align*}
    \Bbf(R) + \frac{1}{2}\sum_{j=1}^{N-1}\frac{1}{2^{dj}}&\sum_{\tau \in \{0,1\}^{dj}} 2^{j} \cdot \Bbf(R_{j,\tau}) \leq \frac{1}{2}\cdot\frac{1}{2^{dN}}\sum_{\tau \in \{0,1\}^{dN}}2^{N}\cdot \Bbf(R_{N,\tau}) \\
    &+ (k+1)\bigg(\Mbf_{V}(R)-\frac{1}{2^{dN}}\sum_{\tau \in \{0,1\}^{dN}}\Mbf_{V}(R_{N,\tau})\bigg).
\end{align*}
We now use Lemma \ref{lm:BranchingByMass} to deduce that $2^{N}\cdot \Bbf(R_{N,\tau}) \leq (k+1)\cdot \Mbf_{V}(R_{N,\tau})$ for $\tau \in \{0,1\}^{dN}$ and so
\begin{align*}
    \Bbf(R) + \frac{1}{2}\sum_{j=1}^{N-1}\frac{1}{2^{dj}}&\sum_{\tau \in \{0,1\}^{dj}} 2^{j} \cdot \Bbf(R_{j,\tau}) \leq \frac{k+1}{2}\cdot\frac{1}{2^{dN}}\sum_{\tau \in \{0,1\}^{dN}} \Mbf_{V}(R_{N,\tau}) \\
    &+ (k+1)\bigg(\Mbf_{V}(R)-\frac{1}{2^{dN}}\sum_{\tau \in \{0,1\}^{dN}}\Mbf_{V}(R_{N,\tau})\bigg).
\end{align*}
It follows that
\begin{align*}
    \frac{1}{2}\sum_{j=0}^{N-1}\frac{1}{2^{dj}}\sum_{\tau \in \{0,1\}^{dj}} 2^{j} \cdot \Bbf(R_{j,\tau}) \leq (k+1)\cdot \Mbf_{V}(R),
\end{align*}
and we obtain \eqref{BranchingUnderCoarsening} after noting that $V(t) \leq \vert t \vert$ for $t \in \R$. 

\section{Proof of Theorem \ref{tm:FIFN} and Corollary \ref{cr:Flat}}\label{s:Main}

In this section, we shall use Theorem \ref{tm:SkeletalFIFN} to establish the main results stated in the introduction.

\subsection{Proof of Theorem \ref{tm:FIFN}}\label{s:FIFN} To prove Theorem \ref{tm:FIFN}, we shall need the following version of the Federer--Fleming deformation theorem:

\begin{proposition}[Deformation Theorem]\label{pp:Deformation} Let $R \in \Nrm_{k+1}(\R^{d})$ and take $\varepsilon > 0$. Suppose that $\partial R \in \Irm_{k}(\R^{d})$. Then there are $P \in \Srm_{k+1,\varepsilon}(\R^{d})$, $Q \in \Irm_{k+1}(\R^{d})$, and $X \in \Nrm_{k+2}(\R^{d})$ such that
\begin{align}\label{cc:Deformation}
    R = P + Q + \partial X.
\end{align}
and the following mass estimates hold with a constant $\gamma > 0$ depending only on $k$ and $d$:
\begin{equation}\label{DeformationEsts}
 \begin{aligned}
    \Mbf(P) &\leq \gamma(\Mbf(R)+\varepsilon \cdot \Mbf(\partial R)), & \Mbf(Q) &\leq \gamma\varepsilon \cdot \Mbf(\partial R), \\
    \Mbf(\partial P) &\leq \gamma \cdot \Mbf(\partial R), & \Mbf(X) &\leq \gamma\varepsilon \cdot \Mbf(R).
\end{aligned}
\end{equation}
\end{proposition}

One can obtain Proposition \ref{pp:Deformation} as an immediate consequence of~\cite[4.2.9]{Federer69book} (after applying a suitable rescaling).

\begin{proof}[Proof of Theorem \ref{tm:FIFN}] Fix $T \in \IBrm_{k}(\R^{d})$. Let $\varepsilon > 0$ and take $R \in \Nrm_{k+1}(\R^{d})$ with
\begin{align}\label{FIFN1}
    \partial R &= T, & \Mbf(R) &\leq \FN^{\circ}(T) + \varepsilon.
\end{align}
We apply the deformation theorem to $R$ at scale $\varepsilon$ to obtain $P \in \Srm_{k+1,\varepsilon}(\R^{d})$, $Q \in \Irm_{k+1}(\R^{d})$, and $X \in \Nrm_{k+2}(\R^{d})$ satisfying \eqref{cc:Deformation} and \eqref{DeformationEsts}. Since $Q \in \Irm_{k+1}(\R^{d})$ and $\partial R \in \Irm_{k}(\R^{d})$, we have $\partial P \in \ISrm_{k,\varepsilon}(\R^{d})$. After rescaling, we can therefore apply Theorem \ref{tm:SkeletalFIFN} to obtain $S \in \ISrm_{k+1,\varepsilon}(\R^{d})$ with
\begin{align}\label{FIFN2}
    \partial S &= \partial P, & \Mbf(S) &\leq C \cdot \Mbf(P).
\end{align}
Notice that $S+Q \in \Irm_{k+1}(\R^{d})$ and that $\partial(S+Q) = \partial R = T$. Combining \eqref{FIFN1}, \eqref{FIFN2}, and \eqref{DeformationEsts} yields
\begin{align*}
    \FI^{\circ}(T) \leq \Mbf(S+Q) \leq C\gamma(\FN^{\circ}(T)+\varepsilon(1+\Mbf(T))) + \gamma \varepsilon \cdot \Mbf(T).
\end{align*}
The result follows since the choice of $\varepsilon > 0$ was arbitrary.
\end{proof}

\subsection{Proof of Corollary \ref{cr:Flat}}\label{s:Flat} In what follows, we identify $\R^{1+d} \cong \R \times \R^{d}$ and define $\tbf: \R^{1+d} \to \R$ and $\pbf: \R^{1+d} \to \R^{d}$ where $\tbf(t,x) = t$ and $\pbf(t,x)=x$ for $(t,x) \in \R^{1+d}$.

\begin{proof}[Proof of Corollary \ref{cr:Flat}] Fix $T \in \Irm_{k}(\R^{d})$ and set
\begin{align*}
    \tilde{T} := \partial([\![0,1]\!] \times T) \in \IBrm_{k}(\R^{1+d}).
\end{align*}
Take $R \in \Nrm_{k+1}(\R^{d})$ with $\FN(T) = \Mbf(T-\partial R) + \Mbf(R)$. Notice that 
\begin{align*}
    \tilde{T} &= \partial([\![0,1]\!] \times (T-\partial R)+[\![0,1]\!] \times \partial R) \\
    &= \partial([\![0,1]\!] \times (T-\partial R) + (\delta_{1} -\delta_{0}) \times R)
\end{align*}
and so
\begin{align}\label{Flat1}
    \FN^{\circ}(\tilde{T}) \leq \Mbf(T-\partial R) + 2\cdot \Mbf(R) \leq 2\cdot \FN(T).
\end{align}
We now appeal to Theorem \ref{tm:FIFN} to find $S \in \Irm_{k+1}(\R^{1+d})$ with 
\begin{align}\label{Flat2}
    \partial S &= \tilde{T}, & \Mbf(S) &\leq C \cdot \FN^{\circ}(\tilde{T}).
\end{align}
For $\mathscr{L}^{1}$-a.e. $t \in [0,1]$, we can use~\cite[4.2.1, 4.3.4, 4.3.6]{Federer69book} to deduce that 
\begin{align}\label{IntegralSlice}
    S \vert_{t} := \partial(S \mvert (-\infty,t) \times \R^{d}) - (\partial S) \mvert ((-\infty,t) \times \R^{d}) \in \Irm_{k}(\R^{1+d}).
\end{align}
Take $t \in [0,1]$ satisfying \eqref{IntegralSlice}. Since both $S \mvert (-\infty,t) \times \R^{d}$ and $(\partial S) \mvert (-\infty,t) \times \R^{d}$ are integer rectifiable, we can use \eqref{IntegralSlice} to deduce that
\begin{align*}
    S \mvert (-\infty,t) \times \R^{d} \in \Irm_{k+1}(\R^{1+d}).
\end{align*}
Notice that
\begin{align*}
    \pbf_{*}((\partial S) \mvert ((-\infty,t) \times \R^{d})) = \pbf_{*}(-\delta_{0} \times T - [\![0,t]\!] \times \partial T) = -T
\end{align*}
and so
\begin{align*}
    S(t) := \pbf_{*}(S\vert_{t}) = \pbf_{*}\partial(S \mvert (-\infty,t) \times \R^{d}) + T.
\end{align*}
It follows that
\begin{align}\label{Flat3}
    \FI(T) \leq \Mbf(S(t)) + \Mbf(\pbf_{*}(S \mvert (-\infty,t) \times \R^{d})) \leq \Mbf(S(t)) + \Mbf(S).
\end{align}
Now we appeal to~\cite[4.3.2 (2)]{Federer69book} to deduce that
\begin{align*}
    \int_{0}^{1} \Mbf(S(t)) \dd t \leq \Mbf(S). 
\end{align*}
We can therefore find $t \in (0,1)$ with $S(t) \in \Irm_{k}(\R^{d})$ and $\Mbf(S(t)) \leq \Mbf(S)$. Combining \eqref{Flat1}, \eqref{Flat2}, and \eqref{Flat3} yields
\begin{align*}
    \FI(T) \leq 2 \cdot \Mbf(S) &\leq 2C \cdot \FN^{\circ}(\tilde{T}) \leq 4C \cdot \FN(T). \qedhere
\end{align*}
\end{proof}


\begin{thebibliography}{10}

\bibitem{AlbertiMarchese23?}
Giovanni Alberti and Andrea Marchese.
\newblock On the structure of flat chains with finite mass.
\newblock arXiv:2311.06099, 2023.

\bibitem{BonicattoDelNinRindler25}
P.~Bonicatto, G.~{Del Nin}, and F.~Rindler.
\newblock Transport of currents and geometric {R}ademacher-type theorems.
\newblock {\em Trans. Amer. Math. Soc.}, 378:4011--4075, 2025.

\bibitem{BonicattoRindlerTurnbull26-I?}
P.~Bonicatto, F.~Rindler, and H.~Turnbull.
\newblock On the strict approximation of currents and space-time trajectories.
\newblock arXiv:2610.29981, 2026.

\bibitem{BrezisMironescu19}
H.~Brezis and P.~Mironescu.
\newblock The {P}lateau problem from the perspective of optimal transport.
\newblock {\em C. R. Math. Acad. Sci. Paris}, 357(7):597--612, 2019.

\bibitem{Brothers1986OpenProblems}
J.~E. Brothers.
\newblock Some open problems in geometric measure theory and its applications
  suggested by participants of the 1984 {AMS} summer institute.
\newblock In W.~K. Allard and F.~J. Almgren, Jr., editors, {\em Geometric
  measure theory and the calculus of variations ({Arcata}, {Calif.}, 1984)},
  volume~44 of {\em Proceedings of Symposia in Pure Mathematics}, pages
  441--464. American Mathematical Society, Providence, RI, 1986.

\bibitem{DunfieldHirani11}
Nathan~M. Dunfield and Anil~N. Hirani.
\newblock The least spanning area of a knot and the optimal bounding chain
  problem.
\newblock In {\em Proceedings of the Twenty-Seventh Annual Symposium on
  Computational Geometry}, pages 135--144. Association for Computing Machinery,
  2011.

\bibitem{Federer69book}
H.~Federer.
\newblock {\em Geometric measure theory}.
\newblock Die Grundlehren der mathematischen Wissenschaften, Band 153.
  Springer-Verlag New York Inc., New York, 1969.

\bibitem{Federer74}
H.~Federer.
\newblock Real flat chains, cochains and variational problems.
\newblock {\em Indiana Univ. Math. J.}, 24:351--407, 1974.

\bibitem{FedererFleming60}
H.~Federer and W.~H. Fleming.
\newblock Normal and integral currents.
\newblock {\em Ann. of Math.}, 72:458--520, 1960.

\bibitem{Federer78}
Herbert Federer.
\newblock Colloquium lectures on geometric measure theory.
\newblock {\em Bull. Amer. Math. Soc.}, 84(3):291--338, 1978.

\bibitem{GHrepo}
L.~Gennaioli, L.~Marinucci, F.~Rindler, and H.~Turnbull.
\newblock Normal and integral filling norms: Lean 4 formal verification.
\newblock \url{https://github.com/frindler/FIFN}, 2026.
\newblock GitHub repository.

\bibitem{Morgan84}
F.~Morgan.
\newblock Area-minimizing currents bounded by higher multiples of curves.
\newblock {\em Rendiconti del Circolo Matematico di Palermo}, 33:37--46, 1984.

\bibitem{Schrijver86}
A.~Schrijver.
\newblock {\em Theory of linear and integer programming}.
\newblock Wiley-Interscience Series in Discrete Mathematics. John Wiley \&
  Sons, Ltd., Chichester, 1986.

\bibitem{White84}
B.~White.
\newblock The least area bounded by multiples of a curve.
\newblock {\em Proceedings of the American Mathematical Society},
  90(2):230--232, 1984.

\bibitem{White98}
B.~White.
\newblock The mathematics of {F}. {J}. {A}lmgren, {J}r.
\newblock {\em J. Geom. Anal.}, 8(5):681--702, 1998.
\newblock Dedicated to the memory of Fred Almgren.

\bibitem{Young63}
L.~C. Young.
\newblock Some extremal questions for simplicial complexes {V. T}he relative
  area of a {Klein} bottle.
\newblock {\em Rendiconti del Circolo Matematico di Palermo}, 12:257--274,
  1963.

\bibitem{Young18}
R.~Young.
\newblock Quantitative nonorientability of embedded cycles.
\newblock {\em Duke Mathematics Journal}, 167(1):41--108, 2018.

\end{thebibliography}
\end{document}